\documentclass[11pt,reqno]{amsart}
\usepackage[letterpaper,textwidth=5.85in,textheight=8.6in,centering]{geometry}
\usepackage[T1]{fontenc}
\usepackage{lmodern}
\ifdefined\pdfglyphtounicode
\pdfglyphtounicode{parenleftbig}{0028}
\pdfglyphtounicode{parenrightbig}{0029}
\pdfglyphtounicode{summationtext}{2211}
\pdfglyphtounicode{summationdisplay}{2211}
\pdfglyphtounicode{producttext}{220F}
\pdfglyphtounicode{productdisplay}{220F}
\pdfglyphtounicode{integraltext}{222B}
\pdfglyphtounicode{integraldisplay}{222B}
\fi
\usepackage{amsmath,amssymb,mathtools,array,booktabs,longtable,microtype}
\usepackage{tikz}
\usepackage[hypertexnames=false,hidelinks]{hyperref}
\hypersetup{pdftitle={The geometry of spectral variance},pdfauthor={Enrique Becerra, Ludmil Katzarkov, Ernesto Lupercio}}
\numberwithin{equation}{section}
\newtheorem{theorem}{Theorem}[section]
\newtheorem{proposition}[theorem]{Proposition}
\newtheorem{lemma}[theorem]{Lemma}
\newtheorem{corollary}[theorem]{Corollary}
\theoremstyle{definition}
\newtheorem{example}[theorem]{Example}

\newcommand{\C}{\mathbb C}
\newcommand{\Z}{\mathbb Z}
\newcommand{\Q}{\mathbb Q}
\newcommand{\PP}{\mathbb P}
\newcommand{\Sp}{\operatorname{Sp}}
\newcommand{\Var}{\operatorname{Var}}

\newcommand{\td}{\operatorname{td}}
\newcommand{\ch}{\operatorname{ch}}
\newcommand{\Gr}{\operatorname{Gr}}
\newcommand{\one}{\mathbf 1}
\newcommand{\BE}{\mathcal B}
\newcommand{\floor}[1]{\lfloor #1\rfloor}

\newcommand{\eps}{\varepsilon}
\title[The geometry of spectral variance]{The geometry of spectral variance}
\author{Enrique Becerra}
\author{Ludmil Katzarkov}
\author{Ernesto Lupercio}
\thanks{E. Becerra and E. Lupercio, Departamento de Matem\'aticas,
Cinvestav-IPN, Ciudad de M\'exico, Mexico.
E. Lupercio, \href{mailto:lupercio@math.cinvestav.mx}{\texttt{lupercio@math.cinvestav.mx}}}
\thanks{L. Katzarkov, Simons Center for Geometry and Physics, Stony Brook
University, Stony Brook, NY, USA, and International Center for Mathematical
Sciences--Sofia, Institute of Mathematics and Informatics, Bulgarian
Academy of Sciences, Sofia, Bulgaria. \href{mailto:Ludmil.Katzarkov@stonybrook.edu}{\texttt{Ludmil.Katzarkov@stonybrook.edu}}}
\thanks{\textit{Corresponding author.} Enrique Becerra, \href{mailto:ebecerra@math.cinvestav.mx}{\texttt{ebecerra@math.cinvestav.mx}}}
\date{}
\theoremstyle{plain}
\newtheorem*{counterexample}{Theorem}
\begin{document}
\begin{abstract}
We disprove Hertling's conjecture that the variance of the spectral
numbers of an isolated hypersurface singularity is at most one
twelfth of their range.

Our threefolds have a common tangent cone, singular along a line. A cyclic group
of order thirteen acts freely on the Milnor fibre of the transverse
principal part. In the Bernoulli sum which determines the defect,
the constants contribute $1/6$ and the whole cohomology only
$7/78$. Passing to reduced cohomology reverses the sign.

On a toric resolution we find the same subtraction in the lattice
sums for a facet of the Newton polyhedron and one of its vertices.
We give a logarithmic Libgober--Wood formula for the second
moment of any isolated hypersurface singularity.

For weighted homogeneous germs we deduce Hertling's equality
from the modular transformation law of the elliptic genus.
For our threefolds half the spectral width is $10/7$.
The same law would require a larger index for a holomorphic
scalar genus with the given spectrum.
\end{abstract}
\maketitle

\section*{Introduction}

The hypersurface singularity at the origin defined by
\begin{equation}\tag{I.1}\label{eq:sequel-septic}
 F=x^7+y^7+xz^6+wy^5z+w^3x^3y+w^8
\end{equation}
has $1386$ spectral numbers, symmetrically distributed about $2$,
the least being $4/7$ and the greatest $24/7$. Hertling
conjectured that the variance of the spectral
numbers of an isolated hypersurface singularity is at most one
twelfth of their range~\cite{Her}. The sum of the squared deviations
from the mean should therefore be at most $1386\cdot5/21=330$.
It is
\[
                         330+\frac1{728}.
\]
Where does the extra fraction come from? We shall see that it is
due to the omission of the constant functions from the cohomology
of a transverse Milnor fibre.

The example announced in~\cite{BKL} belongs to the following family of counterexamples.

\begin{counterexample}
For each integer $k\geq1$ let $F_k=F-w^8+w^{7+k}$. Then $F_k$
has an isolated critical point at the origin, of Milnor number
$\mu_k=1296+90k$. Its least and greatest spectral numbers are
$4/7$ and $24/7$, and
\[
 \Var(F_k)=\frac5{21}+\frac{k}{91(7+k)\mu_k}.
\]
\end{counterexample}

For $F=F_1$, which we call the septic after the degree of its
tangent cone, the variance exceeds $5/21$ by $1/1\,009\,008$.

For a germ $f:(\C^N,0)\to(\C,0)$ with an isolated critical point of
Milnor number $\mu$ we write the spectral numbers in increasing
order, $\alpha_1\leq\cdots\leq\alpha_\mu$, with the convention
$\alpha_i+\alpha_{\mu+1-i}=N$. We put
\[
 W_f=\alpha_\mu-\alpha_1,\qquad M_2(f)=\sum_i(\alpha_i-N/2)^2,
 \qquad \Delta(f)=\frac{\mu W_f}{12}-M_2(f).
\]
Thus $\Var(f)=M_2(f)/\mu$, and the conjecture asserts that the
\emph{variance defect} $\Delta(f)$ is nonnegative. For the septic
$\Delta(F)=-1/728$.

\subsection*{The singular line}
The tangent cone of $F$ is singular along the $w$-axis, and its
section by $w=1$ has at $(0,0,0,1)$ a singularity with weighted
homogeneous principal part
\[
                       g=x^3y+y^5z+xz^6.
\]
Although $g$ has one variable fewer than $F$, its least spectral
number is again $4/7$, as one sees by adding the weights
$(25,16,11)/91$.

Start with the Fermat cone of degree seven in four variables,
whose spectrum has the same endpoints as that of $F$. For each
of the ninety spectral numbers $a$ of $g$ we must subtract from
this spectrum seven equally spaced points in $(a,a+1]$ and add
eight. By the Steenbrink--Saito formula (Lemma~\ref{lem:prog})
the two progressions are
\[
 a+\frac{j+\beta}{q},\qquad 0\leq j<q,\qquad q=7,8,
 \qquad \beta=1-\{7a\},
\]
where braces denote fractional part. Thus if we take the step of
each progression as unit, its first point lies at the same
distance $\beta$ from $a$ in both cases.

Suppose for a moment that we spread the extra unit of mass
uniformly over this interval. Its second moment about $2$ would
be $(a-3/2)^2+1/12$, and on summing over $a$ we should obtain
\[
 M_2(g)+\frac{\mu(g)}{12}
    =\frac{\mu(g)}{12}(W_g+1)=\frac{\mu(g)W_F}{12}.
\]
Here we have used Hertling's equality for weighted homogeneous
singularities and the fact that $W_g+1=W_F$, since the least
spectral numbers agree. As the Fermat cone also satisfies
equality, the uniform distribution would give exactly the
proposed bound.

To find the defect we subtract the actual second moment from
the uniform one. Since the displacements from $a+1/2$ add up
to $\beta-1/2$ in either progression, the mixed terms in the
sums of squares about $2$ cancel for each $a$ separately.
The contribution of $a$ to the defect is
\[
       \left(\frac17-\frac18\right)B_2(\{7a\}),
       \qquad B_2(x)=x^2-x+\frac16 .
\]
The factor seven in $\{7a\}$ comes from the monodromy. As we
go once round the origin on the singular line, the transverse
Milnor value goes seven times round zero in the opposite direction.
A spectral number $a$ of $g$ gives the eigenvalue $e^{-2\pi i a}$
of its monodromy $T$, and hence $e^{2\pi i\,7a}$ of $T^{-7}$.
Since $B_2(1-x)=B_2(x)$, we may equally well sum over the eigenvalues
of $T^7$ on the reduced cohomology of the Milnor fibre $M$ of $g$.

The group $G=\langle T^7\rangle$ has order thirteen and acts freely on $M$.
As $\chi(M)=91$ we have $\chi(M/G)=7$, and each cell of $M/G$
lifts to a free orbit of cells. Only $H^0(M)$ and $H^2(M)$ occur,
both with a plus sign in the alternating character, and hence
\[
                  H^0(M)\oplus H^2(M)\simeq\C[G]^{\oplus7}.
\]
If we give the eigenvalue $e^{2\pi i\theta}$ weight $B_2(\theta)$,
$0\leq\theta<1$, each copy of $\C[G]$ contributes
$\sum_{j=0}^{12}B_2(j/13)=1/78$. The constants alone contribute
$B_2(0)=1/6$, more than the seven copies together. The spectrum
uses the reduced cohomology $H^2(M)$, so we subtract $1/6$ and find
\[
 \Delta(F)=\left(\frac17-\frac18\right)
           \left(\frac7{78}-\frac16\right)=-\frac1{728}.
\]
Replacing eight by $7+k$ gives the whole family. The proof is
in Section~\ref{sec:septic-model}.

\subsection*{The choice of the tangent cone}
We can now read the argument backwards. Suppose that a surface
in $\PP^3$ of degree $d$ has just one singular point, with
an isolated weighted homogeneous principal part $g$. To obtain
the cancellation of the uniform terms we ask that the weights
of $g$ add up to $4/d$. Suppose also that the $d$th power of
its monodromy generates a group of order $m$ acting freely on
the Milnor fibre. There are then $(\mu(g)+1)/m$ copies of the
regular representation, each contributing $1/(6m)$. For the
constants to contribute more than all these copies together
we need just
\[
                       m^2>\mu(g)+1 .
\]
For our $g$ we have $7(25+16+11)/91=4$. The seventh power of
monodromy multiplies each coordinate by a primitive thirteenth
root of unity, giving a free action, and $13^2>91$. Homogenizing
$g$ to degree seven gives $w^3x^3y+wy^5z+xz^6$. Adding $x^7+y^7$,
of higher weight in the chart $w=1$, gives a projective surface
smooth away from $[0:0:0:1]$. Finally $w^8$ is nonzero there.

\subsection*{Why threefolds?}
In three variables the transverse Milnor fibre is a curve.
Its alternating character is the character of the constants
minus that of $H^1$, so in solving for $H^1$ we get $+1/6$
from the constants. For a free action the Bernoulli sum is
positive. Shorter orbits can make it negative, as for a quartic
tangent curve with an ordinary cusp. Here the least transverse
spectral number is $5/6$, and its excess over $3/4$ more than
compensates for the negative sum.

For a cone of degree $d$ in $N$ variables over a reduced
hypersurface with isolated singularities, the Yomdin condition
requires the first added term to be nonzero at each singular
point. If every transverse spectral number is at least $N/d$,
Theorem~\ref{th:moment} expresses the defect in terms of the
transverse defects, the excesses of the least spectral numbers
over $N/d$ and a monodromy sum.

For surfaces suppose the projective tangent curve is singular
of degree $d\geq3$. If at each singular point the transverse germ
has a weighted homogeneous principal part with an isolated
critical point and sum of weights at least $3/d$, Theorem~\ref{th:surface}
gives a strictly positive lower bound for the defect.
Does Hertling's inequality hold for every isolated hypersurface
singularity in $\C^3$?

\subsection*{The second moment on a resolution}
Can one find the line of constants on a resolution of the septic?
For an arbitrary isolated hypersurface singularity in $N$ variables
we express the second moment in the form
\[
               M_2(f)=\frac{N\mu(f)}{12}+(-1)^{N-1}G_\pi(f),
\]
where $\pi$ is an embedded log resolution as in
Section~\ref{sec:character}. The second moment is the second
derivative at zero of $\sum_i e^{s(\alpha_i-N/2)}$. In the formula
for this sum on a resolution a stratum where $r$ components meet
carries a factor $(-2\sinh(s/2))^{r-1}$, which vanishes to order
$r-1$. Thus on a single component we differentiate twice, on a
double intersection only once, and on a triple intersection we
need only the value at zero.
Higher intersections enter through the boundaries of these strata.

There is a cyclic cover of each open stratum. We apply a
logarithmic form of the Libgober--Wood identity~\cite{LW} to
the line bundles associated to the characters of the cover.
In the resulting intersection formula (Theorem~\ref{th:global})
the self-intersection of a boundary divisor with residue $\rho$
occurs with coefficient
\[
                     (1/2-\rho)^2-1/12=B_2(\rho).
\]
Thus the same polynomial occurs on the singular line and on
the resolution. Corollary~\ref{cor:comparison} compares the two
sums for a Yomdin singularity without any restriction on the
least transverse spectral numbers.

For the septic the conjecture would give $G_\pi(F)\geq132$,
and the intersection formula gives $132-1/728$. To locate
the constants we blow up the origin and consider the fibre
over the one singular point of the projective tangent cone.
In the chart $w=t$, $(x,y,z)=t(u,v,s)$ the pullback of $F$
has thirty-one compact Newton faces. When we group the toric
orbits according to their faces, twenty-eight of the faces
cancel in pairs (Section~\ref{sec:local-cancellation}).

The other three are a pyramid, its base and the vertex opposite
the base. Each face contributes a sum over the lattice points
in the half-open parallelepiped spanned by its vertices. Project
the parallelepiped of the pyramid along the $t$-axis. The $91$
lattice points in the image give the seven copies of the regular
representation. The origin represents the constants. The points
above it cancel against the contribution of the vertex, while
the base determines which endpoints to include in the progressions.
The cancellation takes place in the Hodge character, before
differentiation, and is independent of the subdivision used to
resolve the singularity.

The factor contributed by each logarithmic Chern root in
Theorem~\ref{th:LW} is the constant term of the characteristic
series of the elliptic genus. For a weighted homogeneous singularity
the modular transformation law of the genus implies Hertling's
equality (Theorem~\ref{th:weighted-genus}). Can the centred
spectrum of the septic likewise be the constant term of a
holomorphic scalar genus of index $W_F/2=10/7$ for the full
modular group? The obstruction is the same $-1/728$ that
we found on the transverse Milnor fibre.

\section{The second moment of the spectrum}\label{sec:opening}\label{sec:septic}

\subsection{Cutting the circle}

The fractions $1/7$ and $1/8$ in $\Delta(F)$ are the spacings
of two sets of points on a circle of circumference one. What
does the position of the first point contribute to the second
moment?

Mark $\ell$ equally spaced points on the circle, cut it and
identify it with $(0,1]$. Moving the cut translates the set of
marks on the interval, so their variance is independent of the
cut. Their second moment about $1/2$ depends on it.

Give each mark mass one and suppose that the first lies at
$\beta/\ell$, where $0<\beta\leq1$. Then
\begin{equation}\label{eq:phase-circle}
 \sum_{j=0}^{\ell-1}\left(\frac{j+\beta}{\ell}-\frac12\right)^2
    =\frac{\ell}{12}+\frac{B_2(\beta)}{\ell},
 \qquad B_2(x)=x^2-x+\frac16.
\end{equation}
Indeed, the sum of the squares of the deviations from the mean
of the marks is $(\ell^2-1)/(12\ell)$, and as their mean is
$1/2+(\beta-1/2)/\ell$, measuring from $1/2$ adds
$(\beta-1/2)^2/\ell$.

If we spread the same mass uniformly over the interval we obtain
just the first term of \eqref{eq:phase-circle}, namely $\ell/12$.
The second term gives the correction for the position of the cut.
In the application to the septic $\ell$ changes from seven to
eight and $\beta$ stays fixed.

For an isolated hypersurface singularity the points on the circle
are the eigenvalues of monodromy. An eigenvalue
$\exp(-2\pi i\alpha)$ determines $\alpha$ only modulo integers,
and we need the actual values of $\alpha$ to form the second
moment. The Hodge filtration on vanishing cohomology specifies
the lifts and their multiplicities~\cite{Ste}. In our convention
the Hodge index is $p=\lfloor N-\alpha\rfloor$. If we write
the eigenvalue as $e^{2\pi i\theta}$ with $0\leq\theta<1$, then
$\alpha=N-p-\theta$.

By spectral symmetry $W_f=N-2\alpha_1$. Since $\Var(f)=M_2(f)/\mu$,
Hertling's proposed bound takes the form
\begin{equation}\label{eq:bound}
  \Var(f)\leq W_f/12,\qquad\text{or equivalently}\qquad\Delta(f)\geq0.
\end{equation}
Br\'elivet proved the inequality for plane curves~\cite{Bre}, and Shi,
Wang and Zuo verified it for trimodal singularities~\cite{SWZ}. For the
Tjurina spectrum, Jung, Kim, Saito and Yoon give counterexamples to the
analogous inequality in its original form~\cite[Theorem~3.1]{JKSY}.

\subsection{Hertling's equality}\label{sec:weighted-equality}

On an interval of length $W$ the uniform probability measure has
variance $W^2/12$, whereas the spectrum of a weighted homogeneous
germ of width $W$ has variance $W/12$. Why does the factor $1/12$
occur in both formulae, and why does the width enter linearly
in the second?

Suppose that $f$ has an isolated critical point at the origin and
is weighted homogeneous of degree one, with positive weights
$w_1,\ldots,w_N$. To each variable of weight $w_i$ corresponds a
partial derivative of weight $1-w_i$. Since these derivatives
form a regular sequence, the Hilbert series of the Jacobian
algebra, shifted by the weight of the volume form, gives the
spectral polynomial $\Sp_f(t)=\sum_i t^{\alpha_i}$~\cite{Ste,Her},
\[
 \Sp_f(t)=t^{\sum_i w_i}\prod_{i=1}^N\frac{1-t^{1-w_i}}{1-t^{w_i}},
 \qquad \alpha_1=\sum_i w_i.
\]
To bring out the part played by the interval, consider the
centred moment generating function of the uniform measure on $[0,1]$,
\[
 \int_0^1 e^{s(t-1/2)}\,dt=\frac{\sinh(s/2)}{s/2}
                         =1+\frac{s^2}{24}+O(s^4).
\]
Denote its reciprocal by $\widehat A(s)=(s/2)/\sinh(s/2)$.
Putting $t=e^s$ in the spectral polynomial, centring the exponents
and dividing by the Milnor number $Z_f(0)=\mu$, we obtain
\begin{equation}\label{eq:weighted-character}
 \frac{Z_f(s)}{\mu}=\prod_{i=1}^N
       \frac{\widehat A(w_i s)}{\widehat A((1-w_i)s)},
 \qquad Z_f(s)=\sum_i e^{s(\alpha_i-N/2)}.
\end{equation}
By symmetry $Z'_f(0)=0$ and hence $(\log Z_f)''(0)=\Var(f)$.
Now $\log\widehat A(s)=-s^2/24+O(s^4)$, so that the contribution
of the $i$th quotient to the variance is $((1-w_i)^2-w_i^2)/12$.
The two weights add up to one. The difference of their squares
is therefore their difference, $1-2w_i$, and on summing we obtain
Hertling's equality~\cite{Her},
\[
 \Var(f)=\frac{N-2\sum_i w_i}{12}=\frac{W_f}{12}.
\]
On a resolution the same quadratic term occurs in a different
guise. The function $\widehat A(x)$ is the even factor in the
Todd series $x/(1-e^{-x})=e^{x/2}\widehat A(x)$.

\section{Yomdin perturbations}\label{sec:yomdin}

In the septic replace $w^8$ by $w^{7+k}$, leaving the tangent
cone fixed. Each spectral number of the transverse singularity
then gives us two progressions, one of length $7+k$ to be added
to the spectrum of the Fermat cone and one of length $7$ to be
subtracted. The length of the step changes with $k$, while
the fraction of a step at which each progression begins is
determined by the tangent cone.

We make the calculation in arbitrary dimension. Let $H$ be
homogeneous of degree $d\geq2$ in $N\geq3$ variables and suppose
that the hypersurface $H=0$ in $\PP^{N-1}$ is reduced and has only
finitely many singular points. Each singular point $p$ determines
a singular line of the affine cone, and a local equation $g_p$
of the projective hypersurface at $p$ gives the transverse
singularity in $N-1$ variables. Write $\mu_p$ for its Milnor number,
$\Sp(g_p)$ for its multiset of spectral numbers and $\alpha_p$
for the least of them.

For $k\geq1$ choose a homogeneous polynomial $P_{d+k}$ of degree
$d+k$ which is nonzero at each $p$ (the \emph{Yomdin condition}).
One can, for instance, take the $(d+k)$th power of a linear form
$\ell$ whose hyperplane misses all the singular points. If $R$
is any holomorphic germ of order greater than $d+k$, the germ
$F_k=H+P_{d+k}+R$ has an isolated critical point at the origin,
and by the formula of Luengo and Melle~\cite[Theorem~2]{LM}
\begin{equation}\label{eq:mu}
 \mu(F_k)=(d-1)^N+k\sum_p\mu_p .
\end{equation}
The first summand counts the spectral numbers of the Fermat cone
$U_{N,d}=\sum_{i=1}^N x_i^d$, which has least exponent $N/d$ and
width $W_0=N-2N/d$. The second gives the net increase in their
number, namely $k$ for each transverse spectral number. If $\alpha_p\geq N/d$ for every $p$, then $F_k$ and the Fermat
cone have the same endpoints by Lemma~\ref{lem:prog}. We call
this hypothesis the \emph{endpoint condition}.

For $d\geq N$ the condition has a geometric interpretation. Put
$D=\{H=0\}\subset\PP^{N-1}$, so that
$K_{\PP^{N-1}}+(N/d)D\sim_{\Q}0$. Since
$\operatorname{lct}_p(D)=\min(1,\alpha_p)$ at each singular
point~\cite{Bud,Ste}, the condition says precisely that the pair
$(\PP^{N-1},(N/d)D)$ is log canonical.

\subsection{The two spectral progressions}
To find the common fraction of a step we go once round the origin
on the singular line. In a projective chart containing $p$ write
the ambient coordinates as $s(1,u)$. On the slice with $s\ne0$
fixed, the equation $H=\epsilon$ becomes $g_p(u)=\epsilon s^{-d}$.
As $s$ goes once round zero, the transverse Milnor value goes $d$
times round zero in the opposite direction. The monodromy along
the line is therefore the inverse $d$th power of the transverse
monodromy.

For a transverse spectral number $a$ the distance from $da$ to the
next \emph{strictly larger} integer is $1-\{da\}$, where
$\{x\}=x-\floor{x}$. This is the fraction we need. We write
$\Sp_f(t)=\sum_{a\in\Sp(f)}t^a$, counting multiplicities.

\begin{lemma}\label{lem:prog}
For each $a\in\Sp(g_p)$ set $\beta_d(a)=1-\{da\}$, and for $q\geq1$ put
\[
 L_q(a)=\sum_{j=0}^{q-1}t^{a+(j+\beta_d(a))/q} .
\]
Then the spectral polynomials satisfy
\begin{equation}\label{eq:SpY}
 \Sp_{F_k}(t)=\Sp_{U_{N,d}}(t)+
       \sum_p\sum_{a\in\Sp(g_p)}\bigl(L_{d+k}(a)-L_d(a)\bigr).
\end{equation}
If $\alpha_p\geq N/d$ at every $p$, the first and last exponents of $F_k$ are $N/d$ and $N-N/d$.
\end{lemma}
\begin{proof}
Take first $F_k=H+\ell^{d+k}$ with $\ell$ a sufficiently general
linear form. We use the Steenbrink--Saito
formula~\cite[Theorem~2.5]{Sai} in the form
of~\cite[Remark~3.9, (3.9.1)--(3.9.4)]{DS}. For the two
progressions of a general Yomdin germ see also~\cite[Theorem~1.4]{ALM}.

For each $a$ at $p$ one subtracts $d$ terms at intervals of $1/d$,
starting at $(\floor{da}+1)/d$, and adds $d+k$ terms at intervals
of $1/(d+k)$, starting at $(ka+\floor{da}+1)/(d+k)$. Subtract $a$
from each of the two starting points and measure the difference
in units of the respective step. In both cases the result is
$\floor{da}+1-da=\beta_d(a)$. Thus we obtain $L_d(a)$ and
$L_{d+k}(a)$, with the right endpoint included in both progressions
when $da$ is an integer.

For a general $F_k$, first multiply $R$ by a parameter varying
from one to zero. The forms of degree $d+k$ satisfying the Yomdin
condition constitute the complement of the finitely many hyperplanes
$P_{d+k}(p)=0$. Since this complement is connected we may then
deform $P_{d+k}$ to $\ell^{d+k}$ for sufficiently general $\ell$. By \eqref{eq:mu}
the Milnor number is constant throughout, and hence so is the
spectrum~\cite{Var,Ste}.

The choice of projective chart is immaterial. Besides changing
coordinates we may have to multiply $g_p$ by a unit $v$, but a
local logarithm of $v$ gives a family $e^{t\log v}g_p$ joining
$g_p$ to $vg_p$. The members of this family are contact equivalent,
so again the Milnor number and the spectrum are constant.

Finally, since $0<\beta_d(a)\leq1$, every exponent of $L_q(a)$
strictly exceeds $a$. Even when $a=N/d$, neither progression can
affect the term of exponent $N/d$. This proves the assertion
about the least exponent under the endpoint condition, and the
other endpoint follows by spectral symmetry.
\end{proof}

\subsection{The transverse Bernoulli sum}
The interval $(a,a+1]$ has midpoint $a+1/2$, but both progressions
must be measured from $N/2$, the centre of the whole spectrum.
The displacement of the midpoint is $b=a-(N-1)/2$, just the
deviation of $a$ from the transverse mean. With $\beta=\beta_d(a)$
the sum of squares for a progression of length $q$ is
\[
 S_q(a)=\sum_{j=0}^{q-1}\left(b+\frac{j+\beta}{q}-\frac12\right)^2
       =q\left(b^2+\frac1{12}\right)+2b(\beta-\tfrac12)+\frac{B_2(\beta)}q .
\]
The sum of the displacements $(j+\beta)/q-1/2$ is $\beta-1/2$,
and \eqref{eq:phase-circle} gives the sum of their squares.
Here we use the fact that $\beta$ is the same for both progressions.
The mixed term cancels for each $a$ separately, before any summation
over the transverse spectrum. Since $B_2(1-x)=B_2(x)$, we obtain
\begin{equation}\label{eq:punctual-moment}
 S_{d+k}(a)-S_d(a)
 =k\left(b^2+\frac1{12}\right)-\frac{k}{d(d+k)}B_2(\{da\}).
\end{equation}
The first term is what we should obtain by spreading mass $k$
uniformly over $(a,a+1]$. The second depends on $a$ only through
the class of $da$ modulo integers.

For a transverse germ $g$ put
$\BE_d(g)=\sum_{a\in\Sp(g)}B_2(\{da\})$. To compute this sum
we need only the eigenvalues of the $d$th power of the Milnor
monodromy, counted with their algebraic multiplicities. We may
even invert them all, by the symmetry of $B_2$. Summing
\eqref{eq:punctual-moment} over the spectral numbers at each
singular point now gives
\begin{equation}\label{eq:relative-second}
\begin{split}
 M_2(F_k)-M_2(U_{N,d})
   &=k\sum_p\left(M_2(g_p)+\frac{\mu_p}{12}\right)\\
   &\hphantom{{}={}}-\frac{k}{d(d+k)}\sum_p\BE_d(g_p).
\end{split}
\end{equation}

So far we have imposed no restriction on the least transverse
spectral numbers. It is in passing from the second moment to
the defect that we need to know the width.

\begin{theorem}\label{th:moment}
Suppose $\alpha_p\geq N/d$ at every singular point of the projective hypersurface. Then
\begin{equation}\label{eq:general}
 \Delta(F_k)=k\sum_p\left(\Delta(g_p)+\frac{\mu_p}{6}(\alpha_p-N/d)\right)
       +\frac{k}{d(d+k)}\sum_p\BE_d(g_p).
\end{equation}
Suppose in addition that each $g_p$ is semi-weighted-homogeneous
and its principal part has an isolated critical point at the origin.
If $\alpha_p=N/d$ for every $p$, the formula reduces to
\begin{equation}\label{eq:matching}
 \Delta(F_k)=\frac{k}{d(d+k)}\sum_p\BE_d(g_p).
\end{equation}
\end{theorem}
\begin{proof}
The Fermat cone satisfies Hertling's equality and, by
Lemma~\ref{lem:prog}, has the same width $W_0$ as $F_k$. The
increase in the proposed bound on $M_2$ is therefore
$k\sum_p\mu_p W_0/12$ by \eqref{eq:mu}. Subtract the actual
increase \eqref{eq:relative-second} and divide by $k$. Apart
from the Bernoulli sum, the contribution of $p$ is
\[
 \frac{\mu_p(W_0-1)}{12}-M_2(g_p)
 =\Delta(g_p)+\frac{\mu_p}{12}(W_0-1-W_{g_p}).
\]
Since $W_{g_p}=N-1-2\alpha_p$, the last difference of widths is
$2(\alpha_p-N/d)$. This proves \eqref{eq:general}.

For a semi-weighted-homogeneous germ, putting the terms of
higher weight equal to zero is a $\mu$-constant deformation.
The spectrum is consequently that of the weighted homogeneous
principal part and $\Delta(g_p)=0$ by Hertling's
equality~\cite{Her,Var,Ste}. When $\alpha_p=N/d$ as well, both
terms in parentheses vanish.
\end{proof}

If we drop the endpoint condition of Theorem~\ref{th:moment}, the same
subtraction gives \eqref{eq:general} with the additional term
$\mu(F_k)(W_{F_k}-W_0)/12$ on the right.

For the Newton lift of a single germ see Ma~\cite[Theorem~4,
Proposition~6 and \S22.1]{Ma}. In his notation $C_d(g)=\BE_d(g)$
and the defect is $12\Delta$.

Br\'elivet and Hertling study higher Bernoulli moments of spectral
numbers~\cite{BH}. Eriksson and Freixas i Montplet express a local BCOV
coefficient in terms of the variance and a Bernoulli sum for the Milnor
monodromy of the isolated germ~\cite{EF}. In \eqref{eq:general} it is the
circuit along the singular line of the tangent cone that specifies which
power of transverse monodromy to use.

\subsection{A'Campo's formula}
The dependence of $\BE_d(g)$ on monodromy allows us to compute
it on an embedded log resolution $\pi$ of the transverse germ
$g$ in $N-1$ variables. For each irreducible component $E_i$ of
the total transform, let $m_i$ be its multiplicity and put
$e_i=\chi_c(E_i^\circ\cap\pi^{-1}(0))$, where $E_i^\circ$ is
obtained by deleting the other components from $E_i$ and $\chi_c$
denotes Euler characteristic with compact supports.

\begin{proposition}\label{prop:AC}
The transverse character sum is
\[
 \BE_d(g)=\frac{(-1)^{N-2}}6
       \left(\sum_i e_i\,\frac{\gcd(d,m_i)^2}{m_i}-1\right).
\]
\end{proposition}
\begin{proof}
Let $M$ be the transverse Milnor fibre and $R_m$ the regular
representation of the cyclic group of order $m$, with monodromy acting by
a generator. A'Campo's formula~\cite{AC} gives the traces of all
powers of monodromy and hence identifies the alternating character
of the cohomology of $M$, after semisimplification, with
$\sum_i e_i[R_{m_i}]$. By Milnor's bouquet theorem~\cite{Mil}
the same character is $[\one]+(-1)^{N-2}[\widetilde H^{N-2}(M,\C)]$.

Assign $B_2(\{d\theta\})$ to the eigenvalue $e^{2\pi i\theta}$
and extend by additivity to virtual characters. To evaluate the
result on $R_m$, put $h=\gcd(d,m)$ and $b=m/h$. Raising the
$m$th roots of unity to the $d$th power gives each $b$th root
$h$ times, and by the multiplication formula
$\sum_{j=0}^{b-1}B_2(j/b)=1/(6b)$. Thus $R_m$ contributes
$h^2/(6m)$. To obtain the sum on vanishing cohomology we must
subtract $1/6$ for the constants and multiply by $(-1)^{N-2}$.
\end{proof}

\section{The line of constants}\label{sec:surf}

\subsection{Proof of the theorem in the introduction}\label{sec:septic-model}
Write $H$ for the part of degree seven in \eqref{eq:sequel-septic}.
To apply Theorem~\ref{th:moment} we have to find the singular
points of the projective surface $H=0$ and compute the transverse
Bernoulli sum at each of them.

Let $m_1,\ldots,m_5$ be the values at a singular point of the five
monomials of $H$, in the order in which they occur in
\eqref{eq:sequel-septic}. The four logarithmic derivatives give
four independent linear equations in the $m_i$, since the exponent
vectors of $x^7,y^7,xz^6$ and $w^3x^3y$ are independent. Their
solutions are
\[
 (m_1,m_2,m_3,m_4,m_5)=c(-1,4,1,-6,2).
\]
But the monomials themselves satisfy $m_2^4m_3m_5^2=m_1m_4^6$,
and for $c\ne0$ the quotient of the two sides would be $-16/729$.
Thus all five monomials vanish. In particular $x=y=0$, and now
$H_x=z^6=0$ gives $z=0$. The point $p=[0:0:0:1]$ is indeed singular.

Since $w^{7+k}$ is nonzero at this one point, $F_k=H+w^{7+k}$
has an isolated critical point at the origin for every $k\geq1$.
In the chart $w=1$ the projective surface has equation
$g+x^7+y^7=0$, where
\begin{equation}\label{eq:g}
       g=x^3y+y^5z+xz^6,\qquad
       \deg(x,y,z)=(25,16,11),\qquad \deg g=91.
\end{equation}
The three exponent columns have determinant of absolute value
$91$, so the logarithmic derivatives of $g$ cannot vanish
simultaneously on the torus. On a coordinate plane the equations
$3x^2y+z^6=x^3+5y^4z=y^5+6xz^5=0$ force $x=y=z=0$. Thus $g$ has
an isolated critical point, and since $x^7$ and $y^7$ have weights
$175$ and $112$, the transverse spectrum is that of $g$.

Its Milnor number is $\mu=\prod_{b\in\{25,16,11\}}(91/b-1)=90$.
The weights add up to $(25+16+11)/91=4/7$, the least spectral
number of the Fermat cone in four variables. By Lemma~\ref{lem:prog}
the endpoints for $F_k$ are therefore $4/7$ and $24/7$, and since
$g$ satisfies Hertling's equality, \eqref{eq:matching} reduces
the calculation of the defect to that of $\BE_7(g)$.

On $H=\epsilon$ the substitution $(x,y,z)=w(u,v,s)$ gives the
transverse Milnor value $\epsilon w^{-7}$. A positive turn of $w$
therefore induces the inverse seventh power of transverse
monodromy. We may invert the eigenvalues in the Bernoulli sum
and compute them on the weighted homogeneous principal part.

Let $T$ be the geometric monodromy of $g$ on its Milnor fibre
$M$. With $\zeta=e^{2\pi i/13}$ we have
\[
 T^7=\operatorname{diag}(\zeta^{25},\zeta^{16},\zeta^{11}).
\]
All three coordinate characters have order thirteen. Hence each
nonidentity element of $G=\langle T^7\rangle$ fixes only the
origin in $\C^3$, and $G$ acts freely on $M$.

By Milnor's bouquet theorem~\cite{Mil} the only nonzero
cohomology groups of $M$ are $H^0(M)$ and $H^2(M)$, of
dimensions $1$ and $90$. In particular $\chi(M/G)=91/13=7$.
Each cell of a triangulation of $M/G$ lifts to a free orbit
of cells, so the alternating character of $M$ is seven times
the regular character of $G$. Both cohomology groups enter
with a plus sign. Thus as complex $G$-modules we have
\[
                   H^0(M)\oplus H^2(M)\simeq\C[G]^{\oplus7}.
\]
Since the eigenvalues of a generator on $\C[G]$ are the
thirteenth roots of unity, each copy contributes
\[
                 \sum_{j=0}^{12}B_2(j/13)=\frac1{78}.
\]
The seven copies together contribute less than the constants
alone. But it is the reduced cohomology which enters the
spectrum, and on subtracting $B_2(0)=1/6$ we find
\begin{equation}\label{eq:character13}
                \BE_7(g)=7\left(\frac1{78}\right)-\frac16=-\frac1{13}.
\end{equation}
Substituting in \eqref{eq:matching} and using \eqref{eq:mu}, we obtain
\begin{equation}\label{eq:septicB}
    \Delta(F_k)=-\frac1{13}\left(\frac17-\frac1{7+k}\right),\qquad
    W_{F_k}=\frac{20}{7},\qquad \mu(F_k)=1296+90k .
\end{equation}
The excess in the variance is $-\Delta(F_k)/\mu(F_k)$, as
asserted. For the septic it is $1/(728\cdot1386)=1/1\,009\,008$.\qed

\subsection{Cyclic actions on the Milnor fibre}\label{sec:free-cyclic}

We added the characters of $H^0$ and $H^2$ because $M$ had
even complex dimension. Freeness of the action entered only
when we computed their sum from $\chi(M/G)$. If the orbits
have different lengths we can make the same calculation
separately for each length.

Let $g$ be weighted homogeneous of degree one with weights $u_i$
in $N-1$ variables and an isolated critical
point at zero. The geometric monodromy $T$ multiplies the $i$th coordinate
by $e^{2\pi i u_i}$. Write $M$ for the Milnor fibre in a closed invariant
ball and put $n=N-2\geq1$, $\sigma=(-1)^n$ and $G=\langle T^d\rangle$. The
order $m$ of $G$ is the least positive integer for which $md u_i\in\Z$ for
all $i$.

For $H\leq G$ let $M_H$ consist of the points with stabilizer
exactly $H$. In the following formula we divide $\chi_c(M_H)$
by the \emph{square} of the orbit length $[G:H]$,
\begin{subequations}
\begin{equation}\label{eq:orbit}
 \BE_d(g)=\frac{\sigma}{6}
 \left(\frac{1}{m^2}\sum_{H\leq G}|H|^2\chi_c(M_H)-1\right).
\end{equation}
To see how the two factors arise, triangulate the compact
semialgebraic quotient $M/G$ compatibly with the images of the
$M_H$. The map $M_H\to M_H/G$ is a covering of degree $t=[G:H]$.
An open $j$-simplex of $M_H/G$ lifts to $t$ open simplices, which
$G$ permutes as it permutes the cosets of $H$. They contribute
$(-1)^j[\C[G/H]]$ to the alternating character of the compactly
supported cohomology of $M$.

Summing over these simplices gives one factor of $1/t$, since
$\chi_c(M_H/G)=\chi_c(M_H)/[G:H]$. As $M$ is compact we can
equally well compute the character by Milnor's bouquet
theorem~\cite{Mil}, and so
\[
 [\one]+\sigma[\widetilde H^n(M,\C)]
   =\sum_{H\leq G}\frac{\chi_c(M_H)}{[G:H]}\,[\C[G/H]] .
\]
For the other factor of $1/t$, observe that a generator on
$\C[G/H]$ has as eigenvalues the $t$th roots of unity, whose
Bernoulli sum is $1/(6t)$. Subtracting $1/6$ for the constants
and multiplying by $\sigma$ gives \eqref{eq:orbit}.

If the action is free, every orbit has length $m$. Substitution of
$\chi(M)=1+\sigma\mu(g)$ in \eqref{eq:orbit} gives
\begin{equation}\label{eq:free-parity}
 \BE_d(g)=\frac{\mu(g)+\sigma}{6m^2}-\frac{\sigma}{6}.
\end{equation}
\end{subequations}

In odd fibre dimension the sum for a free action is always
positive. In even dimension it is negative precisely when
$m^2>\mu(g)+1$. For cyclic principal parts $\sum_i x_i^{a_i}x_{i+1}$
with all $du_i$ of the same reduced denominator $m>1$,
this is Ma's parity formula~\cite[Lemma~7]{Ma}.

A free action is not essential to the construction of a
counterexample. In the following example there is one short
orbit, whose contribution is too small to change the sign.

\begin{example}[An octic with nontrivial stabilizers]\label{ex:octic}
Put $F'=H+w^9$, where
\[
 H=x^8+y^8+z^8+x^6yw+y^5zw^2+z^5w^3.
\]
The projective surface $H=0$ has just one singular point,
$[0:0:0:1]$, as we verify below. In the chart $w=1$ the
principal part $g=x^6y+y^5z+z^5$ has weights $(7,8,10)/50$ and
the pure eighth powers have higher weight. At a critical point
of $g$ we have $g_x=6x^5y=0$, and the other two derivatives
then force $x=y=z=0$. Thus $\alpha_{\min}(g)=1/2$ and $\mu(g)=129$.

The coordinate characters of $T^8$ have orders $25,25,5$.
Consequently the five points of the Milnor fibre on the $z$-axis
form a single orbit, and every other orbit has length $25$.
Since $\chi(M)=130$, formula~\eqref{eq:orbit} gives
$6\BE_8(g)=125/25^2+5/5^2-1=-3/5$. By \eqref{eq:mu} and
\eqref{eq:matching} we obtain $\mu(F')=2530$, $W_{F'}=3$ and
$\Delta(F')=-1/720$.

To check the assertion about the projective surface, observe that
the section at $w=0$ is smooth. In the chart $w=1$ we may work
over $\overline{\Q_3}$ by the Nullstellensatz. At a singular point
with $yz=0$ the derivatives force $x=y=z=0$. Otherwise
$H_z=yH_y-H_w-3zH_z=0$ gives
\[
 y^5=-z^4(8z^3+5),\qquad 4y^8=3z^5(4z^3+3).
\]
Since $H_x=0$ gives $x=0$ or $x^2=-3y/4$, the equation $H_y=0$
requires $8y^4+5yz\in\{0,27/64\}$.

Put $a=v_3(y)$ and $b=v_3(z)$, with $v_3(3)=1$. If $3b\leq1$,
the second displayed equation gives $8a\geq 1+8b$. But for
$b<0$ the first gives $5a=7b$, and for $b>0$ it gives $5a=4b$.
Thus $b=0$ and $a=1/8$. If $3b>1$ we have $5a=4b$ and
$8a=5b+2$, whence $(a,b)=(8/7,10/7)$. In the two cases
$8y^4+5yz$ has valuation $1/8$ and $18/7$, respectively,
excluding both possible values.

In the notation of Proposition~\ref{prop:AC} the character of
$T^8$ on $H^2(M)$ is $5R_{25}+R_5-\one$. The width-three
example $f_{18}$ of~\cite[Theorem~1 and \S6.3]{Ma} has phase
multiplicities $10R_{19}-\one$, with $\mu=5103$ and
$\Delta=-1/1824$ in our normalization.
\end{example}

\subsection{A variance bound for Yomdin surfaces}

For a surface the transverse Milnor fibre is a curve. This
reverses the subtraction we made for the septic, since the
alternating character is now the character of the constants
minus that of $H^1$. If the action is free, the Bernoulli sum
is positive by \eqref{eq:free-parity}. Shorter orbits, which
can occur on the coordinate axes, may make the sum negative.
Under the hypotheses of the following theorem, any loss due
to shorter orbits is more than compensated for by the difference
of least spectral numbers in \eqref{eq:general}.

\begin{theorem}\label{th:surface}
Let $F_k=H+P_{d+k}+R$ be a Yomdin germ as in Section~\ref{sec:yomdin}
in three variables, with $d\geq3$, $k\geq1$. Suppose the reduced plane
curve $C=\{H=0\}$ has a finite nonempty singular locus $S$. At each
$p\in S$, suppose that in suitable local analytic coordinates an
equation of $C$ has the form $g_p=h_p+r_p$, where $h_p$ is weighted
homogeneous of degree one with positive rational weights $u_p,v_p$
and has an isolated critical point at the origin. Every monomial of
$r_p$ has weight greater than one. Assume
\[
             d(u_p+v_p)\geq3\qquad (p\in S).
\]
Let $T_p$ be the geometric monodromy of $h_p$ and
$m_p=\operatorname{ord}(T_p^d)$. Then $W_{F_k}=3-6/d$ and
\begin{equation}\label{eq:surf}
 \Delta(F_k)\geq
 \frac16\left(\frac1d-\frac1{d+k}\right)
 \sum_{p\in S}\left(1+\frac{\mu_p-1}{m_p^2}\right)>0 .
\end{equation}
Equality in the first inequality holds if and only if $d(u_p+v_p)=3$
at every $p\in S$.
\end{theorem}

\begin{proof}
It suffices to prove the estimate at each $p$ separately.
Write $g=h_p$, suppressing the subscript $p$ on $u,v,\mu,m$.
As in Theorem~\ref{th:moment}, $g$ has the same spectrum as the
transverse germ, so $\alpha_p=u+v$ and $\Delta(g_p)=0$.
Lemma~\ref{lem:prog} gives the width. Put $\delta=d(u+v)-3$.
By \eqref{eq:general} the contribution of $p$ to
$6d(d+k)\Delta(F_k)/k$ is
\begin{equation}\label{eq:pointbound}
                \mu(d+k)\delta+6\BE_d(g).
\end{equation}
If $\delta=0$, the two eigenvalues of $T^d$ on $\C^2$ are reciprocal. Any
power of $T^d$ fixing a nonzero vector must then have both eigenvalues
equal to one and is the identity. Thus the action on $M$ is free and
\eqref{eq:free-parity} gives exactly $1+(\mu-1)/m^2$ in
\eqref{eq:pointbound}.

Suppose $\delta>0$. Since the fibre has odd dimension, the
greater weight assigned by \eqref{eq:orbit} to points in shorter
orbits decreases the Bernoulli sum. How large a decrease can
we allow? The number $m\delta$ is a positive integer and $d+k\geq4$,
so the first term of \eqref{eq:pointbound} is at least $4\mu/m$.
It suffices to prove that the loss in $6\BE_d(g)$ is strictly
less than this.

Let $r,s$ be the orders of $e^{2\pi i du}$ and $e^{2\pi i dv}$, so
$m=\operatorname{lcm}(r,s)$. Off the coordinate axes every orbit has
length $m$. Let $a_x,a_y$ count the points of $M$ on the two axes. Their
orbits have lengths $r,s$, respectively. Writing $L$ for the loss and
using $\chi(M)=1-\mu$ in \eqref{eq:orbit}, we obtain
\[
 6\BE_d(g)=1+\frac{\mu-1}{m^2}-L,\qquad
 L=a_x\left(\frac1{r^2}-\frac1{m^2}\right)
  +a_y\left(\frac1{s^2}-\frac1{m^2}\right).
\]

For a nonzero first summand we must have $r<m$, and $g$ must
contain a pure power $x^A$ with $A=1/u\geq2$. All $A$ roots on
the axis lie in the ball for a sufficiently small nonzero Milnor
value, so $a_x=A$.

It is the \emph{other} axis which gives a bound on $m/r$.
As the critical point is isolated, the two partial derivatives
cannot both vanish identically on the $y$-axis. There must
therefore be a monomial $x^\epsilon y^b$ with $\epsilon\in\{0,1\}$.
Here $b\geq2$, since there is no linear term and a term $xy$ would
imply $r=s=m$. Multiplication of $\epsilon u+bv=1$ by $dr$ gives
$s\mid rb$, and as $r$ also divides $rb$ we have $m\leq rb$.
On the other hand $bv\leq1$, so
\[
 \mu=(A-1)(1/v-1)\geq(A-1)(b-1)\geq Ab/4 .
\]
The first summand is therefore less than $A/r^2\leq4\mu/(mr)$.
Interchanging the two axes gives the corresponding estimate for the second
summand when it is nonzero.

If both summands occur, then $r,s<m$ and neither can equal
one, since $\operatorname{lcm}(r,s)=m$. In this case
$1/r+1/s\leq1$. If just one occurs we need only $1/r\leq1$
or $1/s\leq1$. Thus in all cases, including $L=0$,
\[
                 L<4\mu/m\leq\mu(d+k)\delta .
\]
Consequently \eqref{eq:pointbound} is strictly greater than
$1+(\mu-1)/m^2$ whenever $\delta>0$. Summing over $S$ proves the bound and
the assertion about equality.
\end{proof}

The same calculation gives Ma's plane-curve formula~\cite[\S21.1,
(62)]{Ma}. Keep the notation $r,s,m,L$ of the proof and put $A=1/u$,
$B=1/v$. In $L$ we may replace $a_x$ by $A$ even when $g$ contains no pure
power of $x$. Indeed, in this case isolation forces a term $x^iy$, so
$s\mid r$ and $r=m$. The coefficient of $a_x$ is then zero. Similarly we
may replace $a_y$ by $B$. Substituting $\mu=(A-1)(B-1)$ gives
\[
 6\BE_d(g)=1-\frac A{r^2}-\frac B{s^2}+\frac{AB}{m^2}.
\]
For a node we may choose any positive rational weights making $xy$ of
degree one. As $\mu_p=1$, the bound \eqref{eq:surf} is independent of this
choice.

\begin{example}[An ordinary quadruple point]\label{ex:sextic}
Take $H=(x^4+y^4)w^2+x^6+y^6$ and $F_k=H+w^{6+k}$. At $w=0$ the six roots
of $x^6+y^6$ are simple. In the chart $w=1$ the equation $H_w=0$ gives
$x^4+y^4=0$ and the other two partial derivatives give
$x^3(4+6x^2)=y^3(4+6y^2)=0$. Each nonzero coordinate would have fourth
power $4/9$. Hence the origin is the only singular point in this chart.

The principal part $x^4+y^4$ has Milnor number nine, and the sixth
power of its weighted monodromy is $-I$, so $m_p=2$. Since both
weights are $1/4$, we have $6(u_p+v_p)=3$ and equality in the
theorem. We obtain
\[
   \mu(F_k)=125+9k,\qquad W_{F_k}=2,\qquad
   \Delta(F_k)=\frac{k}{12(6+k)} .
\]
For $k=1$ the bound for $M_2$ is $134/6$ and the moment is $625/28$. The
difference is $1/84$.
\end{example}

\subsection{Triangle cusps}
For $d=3$ take $H=-xyz$. The projective curve is a triangle,
with an ordinary node at each vertex. If $p>3$ is an integer
and $k=p-3$, the germ $T_{p,p,p}=x^p+y^p+z^p-xyz$ satisfies
the Yomdin condition, since $x^p+y^p+z^p$ is nonzero at each
vertex. Each node has Milnor number one and least exponent
$1=3/d$, so each contributes just $B_2(0)=1/6$ to the Bernoulli
sum. We obtain
\begin{equation}\label{eq:triangle}
 \mu(T_{p,p,p})=3p-1,\qquad W_{T_{p,p,p}}=1,\qquad
 \Delta(T_{p,p,p})=\frac{3}{6}\left(\frac13-\frac1p\right)
                    =\frac{1-3/p}{6}.
\end{equation}

There is a geometric interpretation of $1-3/p$ which applies
to every hyperbolic triangle singularity $T_{a,b,c}$. In
general $6\Delta$ is the degree of the canonical bundle of the
orbifold projective line with three marked points of orders
$a,b,c$.

Indeed, let $T_{a,b,c}=x^a+y^b+z^c-xyz$, where $a,b,c$ are integers at
least two and $1/a+1/b+1/c<1$. Its spectrum~\cite[Theorem~4]{ET} consists
of the endpoints $1,2$ and three strings $1+j/h$, $1\leq j<h$, one for
each entry $h$ of $(a,b,c)$. Thus $\mu=a+b+c-1$ and $W=1$. The same
theorem gives
\[
    M_2(T_{a,b,c})=\frac{\mu}{12}+\frac{\chi_{\rm orb}}6,\qquad
    \chi_{\rm orb}=\frac1a+\frac1b+\frac1c-1 .
\]
Counting repeated orders separately, we find that the orbifold Euler
characteristic is $2-\sum_h(1-1/h)=\chi_{\rm orb}$. The canonical bundle
therefore has degree $-\chi_{\rm orb}=6\Delta$. For $a=b=c=p$ this degree
is $3(1/3-1/p)$, six times the sum of the three nodal contributions in
\eqref{eq:triangle}. Ebeling and Takahashi~\cite[Theorem~21]{ET} give a
corresponding formula in terms of the orbifold invariants of a cusp
together with a finite diagonal symmetry group in $\mathrm{SL}_3(\C)$.

\subsection{The surface question}\label{sec:questions}
The counterexample in four variables gives one in every
larger number of variables. Put $D(f)=\Delta(f)/\mu(f)=W_f/12-\Var(f)$.
For isolated hypersurface singularities in disjoint variables,
the Thom--Sebastiani theorem~\cite{DLTS} gives the spectrum of
$(f\oplus g)(x,y)=f(x)+g(y)$ by adding the spectral numbers of
$f$ and $g$ in pairs, with multiplicities. The widths add, and
so do the variances, since the mixed term is a product of two
centred sums. Hence
\[
 D(f\oplus g)=D(f)+D(g),\qquad
 \Delta(f\oplus g)=\mu(g)\Delta(f)+\mu(f)\Delta(g).
\]
Adjoining a square translates the spectrum by $1/2$ and leaves
$D$ unchanged. The septic therefore gives a counterexample in
every ambient dimension $N\geq4$. If instead we take the sum
of $r$ copies of the septic we obtain
\[
 N=4r,\qquad \mu(F^{\oplus r})=1386^r,\qquad
 D(F^{\oplus r})=-\frac{r}{1\,009\,008}.
\]
Consequently no upper bound for $\Var(f)-W_f/12$ can hold
independently of the dimension. For fixed $N$ we have the
elementary bound $|\alpha_i-N/2|\leq W_f/2<N/2$.
For the same application of Thom--Sebastiani to the germ
$f_{18}$ see~\cite[Corollary~12]{Ma}.

Br\'elivet's theorem~\cite{Bre} settles the case of plane curves.
The question for surfaces is open.

\smallskip
\noindent\textit{Does every isolated hypersurface singularity
in $\C^3$ satisfy $\Delta(f)\geq0$?}
\smallskip

For Yomdin surfaces fix the tangent curve and suppose that
$\alpha_p\geq3/d$ at each of its singular points. It then
suffices to prove the inequality for $k=1$. Indeed, on dividing
\eqref{eq:general} by $k$, the first sum is independent of $k$
and nonnegative by Br\'elivet's theorem, while the second term
is either nonnegative for every $k$ or takes its least value
at $k=1$. Thus the condition for all $k\geq1$ is
\begin{equation}\label{eq:surface-test}
 \sum_p\BE_d(g_p)\ \geq\ -d(d+1)\sum_p
       \left(\Delta(g_p)+\frac{\mu_p}{6}(\alpha_p-3/d)\right).
\end{equation}

A quartic with one ordinary cusp and no other singularities
illustrates the need for the right side of \eqref{eq:surface-test}.
The transverse exponents are $5/6$ and $7/6$, so the Bernoulli
sum is negative, $\BE_4(g_p)=B_2(1/3)+B_2(2/3)=-1/9$.
But $\alpha_p-3/4=1/12$, and the two terms together give
$\Delta(F_k)=\tfrac{k}{36}(1-\tfrac1{4+k})>0$.
The first inequality in \eqref{eq:surf} is strict in this example.

For admissible axial lifts of plane germs, Ma makes a similar
reduction and proves the inequality for germs semi-weighted-homogeneous
in the lifting coordinates, even when the least spectral number
changes~\cite[Theorems~28 and~30]{Ma}. See also
\cite[Corollary~22]{Ma} for width at most $10/7$ or tangent curves
with only $A_1,A_2,A_3$ singularities. For reduced tangent curves
the weak Bernoulli inequalities of~\cite[Theorem~31 and
Corollary~32]{Ma} give $M_2\leq3\mu(F_k)/12$ under the Yomdin
condition. When $\alpha_p\geq3/d$ for every $p$, Hertling's bound
is smaller by $\mu(F_k)/(2d)$.

Proposition~\ref{prop:AC} expresses the left side of
\eqref{eq:surface-test} in terms of the resolution graphs of the
transverse curves. Can one prove the inequality directly from
these graphs?

\section{A logarithmic Libgober--Wood formula}\label{sec:res}

The comparison of two progressions depended on the form of the
Yomdin equation. For an arbitrary isolated hypersurface singularity
we can calculate the second moment on an embedded resolution.
The polynomial $B_2$ occurs again, this time as the coefficient
of a boundary self-intersection.

For a smooth projective variety $Y$ of dimension $e$, Libgober
and Wood~\cite{LW} express a second moment of the Hodge numbers
in terms of two Chern numbers. Writing $\chi^p=\chi(Y,\Omega_Y^p)$,
we have
\[
 \sum_{p=0}^e(-1)^p(p-e/2)^2\chi^p
 =\frac e{12}\int_Yc_e(T_Y)+\frac16\int_Y c_1(T_Y)c_{e-1}(T_Y).
\]
The left-hand side is the second derivative of
$e^{-es/2}\chi_{-e^s}(Y)$ at $s=0$. For the spectrum at infinity
Douai obtains a Libgober--Wood identity from the Newton polytope
and its associated stack~\cite{Dou}.

To apply the formula of Libgober and Wood to the Milnor fibre
we must work on the \emph{open} strata of the resolution. Moreover,
on the cyclic cover of each stratum we need the Hodge numbers
for each character of the covering group separately. We may
work on the smooth projective closure of the stratum if we
allow logarithmic poles along the boundary and take forms with
coefficients in a line bundle determined by the character.

\subsection{The logarithmic Libgober--Wood formula}
Let $Y$ be smooth projective of dimension $e$, $B=\sum_j B_j$ a
reduced simple normal crossings divisor on $Y$, and $L$ a line bundle
on $Y$. Write
\[
 b_j=c_1(\mathcal O_Y(B_j)),\qquad c_i=c_i(T_Y(-\log B)),\qquad
 \eta=c_1(L)+\tfrac12\sum_j b_j .
\]
We put $c_0=1$ and take Chern classes of negative index to be zero.
In the resolution formula the second derivative will enter on
single components. On their intersections we shall also need
the value and the first derivative at zero of the centred character
\[
 C_L(s)=e^{-es/2}\sum_{p=0}^e(-e^s)^p
          \chi\big(Y,L\otimes\Omega^p_Y(\log B)\big).
\]

\begin{theorem}\label{th:LW}
The value and the first two derivatives at the origin are
\begin{align*}
 C_L(0)&=\int_Y c_e, & C_L'(0)&=-\int_Y \eta c_{e-1},\\
 C_L''(0)&=\frac e{12}\int_Y c_e+\frac16\int_Y c_1c_{e-1}
       +\int_Y\left(\eta^2-\frac1{12}\sum_j b_j^2\right)c_{e-2}.
\end{align*}
\end{theorem}
\begin{proof}
By Riemann--Roch, $C_L(s)$ is the integral of the centred exterior
character of $\Omega^1_Y(\log B)$ against $\ch(L)\td(T_Y)$.
The two tangent bundles which occur here are related by the identity
\[
 [T_Y]-[T_Y(-\log B)]=\sum_j([\mathcal O_Y(B_j)]-[\mathcal O_Y])
\]
in $K(Y)$ which follows from the logarithmic tangent sequence.
If $x_1,\ldots,x_e$ are the Chern roots of $T_Y(-\log B)$,
the integrand is therefore
\[
 R\prod_{i=1}^e Q(x_i,s),\qquad
 R=\ch(L)\prod_j\frac{b_j}{1-e^{-b_j}},\qquad
 Q(x,s)=x\frac{\sinh((x-s)/2)}{\sinh(x/2)}.
\]
Indeed, $Q(x,s)=e^{-s/2}x(1-e^{s-x})/(1-e^{-x})$.
To differentiate it we write
\[
 Q(x,s)=x\cosh(s/2)-x\coth(x/2)\sinh(s/2).
\]
Since $x\coth(x/2)$ is regular at zero, we can truncate the
series in the Chern roots at complex degree $e$.

Each undifferentiated factor contributes $Q(x,0)=x$.
In taking at most two derivatives we therefore need only the
terms $R^{(j)}$ of $R$ of degrees $j=0,1,2$.
The Todd series is $e^{b/2}\widehat A(b)$, where $\widehat A$ is
the reciprocal of the centred moment series of the unit interval
(Section~\ref{sec:weighted-equality}). The expansion
$\log(b/(1-e^{-b}))=b/2-b^2/24+O(b^4)$ gives
\[
 R^{(0)}=1,\qquad R^{(1)}=\eta,\qquad
 R^{(2)}=\tfrac12\eta^2-\tfrac1{24}\sum_j b_j^2 .
\]
At $s=0$ the first two derivatives of $Q(x,s)$ are
$-1-x^2/12+O(x^4)$ and $x/4$. The product at zero is $c_e$.
If we differentiate one factor, the
product of the other $e-1$ roots has degree one less than $e$.
Since the derivative has no linear term, only its constant term
multiplied by $R^{(1)}$ contributes.

In the second derivative the terms in which both differentiations
fall on the same factor give $ec_e/4$. For two distinct factors
the product of the constant terms gives, on summing,
$2c_{e-2}R^{(2)}$, and the product of a quadratic term with a
constant gives
\[
 \frac16\sum_{i<j}(x_i^2+x_j^2)\prod_{h\ne i,j}x_h
   =\frac16(c_1c_{e-1}-ec_e).
\]
These three contributions exhaust the terms of degree $e$, and
their sum gives the asserted formula.
\end{proof}

Suppose that $L$ has a flat logarithmic connection with residues
$\rho_j$, so that $c_1(L)=-\sum_j\rho_j b_j$ in complex cohomology.
For the characters of finite order which concern us the equality
holds in rational cohomology. Indeed, a suitable tensor power of $L$
has a nowhere vanishing single-valued horizontal section off the
boundary, whose order along $B_j$ is minus the corresponding multiple
of $\rho_j$. Substituting $\eta=\sum_j(1/2-\rho_j)b_j$ in the
formula for the second derivative, we obtain
\begin{equation}\label{eq:boundary}
 \eta^2-\tfrac1{12}\sum_j b_j^2
  =\sum_j B_2(\rho_j)b_j^2+
     2\sum_{j<h}(1/2-\rho_j)(1/2-\rho_h)b_jb_h .
\end{equation}
The polynomial $B_2$ in \eqref{eq:punctual-moment} arose from a sum
over equally spaced points of an interval. Here the residue supplies
the square $(1/2-\rho_j)^2$ and the Todd series supplies $-1/12$.
Only the self-intersections acquire this correction.

\subsection{The character of the Milnor fibre}\label{sec:character}
Let $f:(\C^N,0)\to(\C,0)$ have an isolated critical point, and
choose a polynomial representative near the origin, as we may by
finite analytic right determinacy. Take an embedded log resolution
$\pi$ by projective modifications, isomorphic over the complement
of $f^{-1}(0)$, and write
$\operatorname{div}(f\circ\pi)=\sum_i m_iE_i$. We require the
reduced fibre $\pi^{-1}(0)_{\mathrm{red}}$ to be a union of components
of this divisor. For $N>1$ it suffices to blow up the origin first,
and for $N=1$ the origin is already a divisor.

For nonempty $I$ set $E_I=\bigcap_{i\in I} E_i$,
\[
 E_I^\circ=E_I\setminus\bigcup_{j\notin I}E_j,\qquad
 B_I=E_I\setminus E_I^\circ,\qquad
 r=|I|,\quad e_I=N-r,\quad m_I=\gcd_{i\in I}m_i .
\]
By our assumption on $\pi^{-1}(0)$, an open stratum meeting the
fibre lies entirely in it. We sum over the $I$ for which $E_I^\circ$
is nonempty and lies over the origin, treating disconnected
intersections one component at a time. The closures of these
strata are smooth and projective. In particular, even when the
strict transform extends outside the fibre, we include its
intersections with divisors over the origin.

The canonical cyclic cover of $E_I^\circ$ has degree $m_I$.
The sign of the residue depends on distinguishing two circuits.
For a positive turn of the Milnor parameter we label the
eigensummands of cohomological transport by the eigenvalues $e^{2\pi i\theta}$, where
$\theta=k/m_I$ and $0\leq k<m_I$. On the resulting local system
a positive turn about the boundary component cut out by $E_j$
acts by $e^{-2\pi i m_j\theta}$. Appendix~\ref{app:comparison}
describes the two circuits on the cover and illustrates the
effect of interchanging a character with its inverse.

Since the cohomology of the open stratum is to be taken with
compact supports, we use the logarithmic extension $L_{I,\theta}$
with residues in $(0,1]$. The residue along this component is
\begin{equation}\label{eq:residue}
 \rho_{I,\theta,j}=\langle m_j\theta\rangle_+,
 \qquad \langle x\rangle_+\in(0,1],\quad \langle x\rangle_+\equiv x\pmod{\Z}.
\end{equation}
In particular the trivial local system extends to $\mathcal O(-B_I)$.
Along a component with local equation $u=0$ the change of frame
from $1$ to $u$ adds $du/u$ to the connection form.
For a smooth projective tangent cone $B$ this choice of residue
subtracts $\chi(B)$ from the contribution of the exceptional divisor
to $G_\pi(f)$, exactly cancelling that of the double strata
(Section~\ref{sec:smooth-cone}).

On $(E_I,B_I)$ write $C_{I,\theta}=C_{L_{I,\theta}}$ and put
$a_\theta=\theta-1/2$, $\eps=(-1)^{N-1}$. Recall that
$Z_f(s)=\sum_{\alpha\in\Sp(f)}e^{s(\alpha-N/2)}$.

\begin{proposition}\label{prop:char}
The centred spectral character is
\begin{equation}\label{eq:resolution}
 Z_f(s)=\eps\left[
   \sum_I(-2\sinh(s/2))^{r-1}\sum_\theta e^{a_\theta s} C_{I,\theta}(s)
           -e^{-Ns/2}\right].
\end{equation}
Only intersections of at most $k+1$ components contribute directly to $Z_f^{(k)}(0)$.
\end{proposition}
\begin{proof}
In the formula of Denef and Loeser for the motivic Milnor fibre,
the cyclic cover of the open stratum of an $r$-fold intersection
has coefficient $(1-\mathbb L)^{r-1}$. The equivariant Hodge
realization of this formula gives the alternating sum of the
nearby cohomology groups~\cite[\S\S3.3, 3.5]{DL}.

To determine the local system on the stratum, write
$f\circ\pi=u w^{m_I}$ locally along $E_I^\circ$. Let $\chi$ be
the character of a nearby eigenspace (denoted by $\alpha$
in~\cite[\S4.2]{DLIgusa}), with eigenvalue $e^{2\pi i\theta}$,
$0\leq\theta<1$. Denef and Loeser use the sheaf
$\mathcal F_\chi=j_*g'^*K_{-\theta}$
\cite[proof of Theorem~4.2.1, immediately before Lemma~4.2.2]{DLIgusa}.
On our open stratum this sheaf is locally $u^*K_{-\theta}$
\cite[proof of Lemma~4.2.2(2)]{DLIgusa}. A positive circuit about
zero acts on $K_{-\theta}$ by $e^{-2\pi i\theta}$.

At a general point of the boundary component cut out by $E_j$
we have $u=z_j^{m_j}u_0$ with $u_0$ invertible. As $z_j$ goes
once round zero, $u$ goes round zero $m_j$ times, and hence the
pullback has monodromy $e^{-2\pi i m_j\theta}$. The connection
$d+\rho\,dz_j/z_j$ has horizontal monodromy $e^{-2\pi i\rho}$,
so its residue must be congruent to $m_j\theta$ modulo integers.
Taking the representative in $(0,1]$ for compact supports gives
\eqref{eq:residue}. In particular the residue is $1$ whenever
$m_j\theta$ is integral.

In the signed Hodge character
$\sum_{p,k}(-1)^k\dim\operatorname{Gr}_F^p H_c^k\,y^p$ the Tate
class contributes $y$. With the same convention for semisimple
monodromy, the spectrum formula of Denef and Loeser assigns to
our eigenspace the further factor $y^\theta$
\cite[Corollary~4.3.1]{DLIgusa}. For the coefficient of each
integral power we use Lemma~\ref{lem:deligne}, which gives the
signed Euler characteristic of the logarithmic forms with
coefficients in the extension for compact supports.

We subtract $1$ for the constants. Since the reduced cohomology
is concentrated in degree $N-1$, we multiply by $\eps$. To check
the resulting exponents, take a spectral number $\alpha$. Its
Hodge index is $p=\lfloor N-\alpha\rfloor$ and its eigenvalue is
$e^{-2\pi i\alpha}$, so that $\theta\in[0,1)$ is the fractional
part of $N-\alpha$. The two powers of $y$ therefore give
$y^{p+\theta}=y^{N-\alpha}$, even when $\theta=0$. By spectral
symmetry the sum of these reflected terms is
$\Sp_f(y)$~\cite[(2.4.4)--(2.4.6)]{DSLimit}.

Finally, put $y=e^s$ and centre at $N/2$. The factor
$1-e^s=-2e^{s/2}\sinh(s/2)$ occurs to the power $r-1$.
Since $r-1+e_I=N-1$, centring the Hodge character of the
stratum at half its dimension leaves precisely the factor
$e^{(\theta-1/2)s}$ in \eqref{eq:resolution}. Each
$C_{I,\theta}(s)$ is a finite sum of exponentials, regular at
zero, whereas the crossing factor vanishes to order $r-1$.
This proves the assertion about derivatives.
\end{proof}

\subsection{Single, double and triple strata}
The factor $-2\sinh(s/2)$ in \eqref{eq:resolution} is $Q(0,s)$.
Thus the series $Q$ in the proof of Theorem~\ref{th:LW} occurs once for
each logarithmic Chern root of the stratum and, with $x=0$,
once for each additional component through it.
For the second moment we need the character of a single component
to second order, that of a double intersection to first order,
and only the value at zero for a triple intersection.

For each $I$ in the sum put $c_i=c_i(T_{E_I}(-\log B_I))$,
write $b_j$ for the boundary classes and set
$\eta_\theta=c_1(L_{I,\theta})+\tfrac12\sum b_j$.
We shall use four intersection numbers,
\[
\begin{aligned}
 A_I&=\int_{E_I}c_{e_I}=\chi_c(E_I^\circ),&
 T_I&=\int_{E_I}c_1c_{e_I-1},\\
 U_{I,\theta}&=\int_{E_I}\eta_\theta c_{e_I-1},&
 V_{I,\theta}&=\int_{E_I}\left(\eta_\theta^2-\tfrac1{12}\sum_j b_j^2\right)c_{e_I-2}.
\end{aligned}
\]
The second equality for $A_I$ is logarithmic Gauss--Bonnet.
Only $U_{I,\theta}$ and $V_{I,\theta}$ depend on the character,
and by \eqref{eq:residue} both can be computed from the
multiplicities and intersection numbers on the resolution.

\begin{theorem}\label{th:global}
The second moment satisfies
\[
 M_2(f)=\frac{N\mu(f)}{12}+\eps G_\pi(f),
\]
where
\begin{align}
 G_\pi(f)={}&
 \sum_{|I|=1}\left(\frac{A_I}{6m_I}+\frac{m_IT_I}{6}
                 +\sum_\theta(V_{I,\theta}-2a_\theta U_{I,\theta})\right)
 \notag\\
 &+2\sum_{|I|=2}\sum_\theta(U_{I,\theta}-a_\theta A_I)
       +2\sum_{|I|=3}m_I A_I-\frac{N(3N-1)}{12}.
 \label{eq:G}
\end{align}
This total is independent of the resolution. Its relation to the defect is
\begin{equation}\label{eq:deltares}
 \Delta(f)=-\mu(f)\alpha_{\min}(f)/6-\eps G_\pi(f).
\end{equation}
\end{theorem}
\begin{proof}
For a fixed stratum and character, put
$J(s)=e^{a_\theta s}C_{I,\theta}(s)$. By Theorem~\ref{th:LW}
we have $J(0)=A_I$, $J'(0)=a_\theta A_I-U_{I,\theta}$ and
\[
 J''(0)=(e_I/12+a_\theta^2)A_I+T_I/6+V_{I,\theta}-2a_\theta U_{I,\theta}.
\]
For this character at an $r$-fold intersection we must take
the second derivative at zero of
$(-2\sinh(s/2))^{r-1}J(s)$. Since $-2\sinh(s/2)=-s+O(s^3)$,
we obtain $J''(0)$ for $r=1$, $-2J'(0)$ for $r=2$, $2J(0)$
for $r=3$ and zero for $r\geq4$.

This accounts for the double and triple intersections. On a
single component we sum over the characters, using the identity
\[
 \sum_{k=0}^{m-1}(k/m-1/2)^2=m/12+1/(6m)
\]
to obtain $Nm_I/12+1/(6m_I)$ as the coefficient of $A_I$.
The first term involves just the sum which gives the Milnor
number. Indeed, evaluating \eqref{eq:resolution} at zero, we find
\[
 \mu(f)=\eps\Big(\sum_{|I|=1}m_I A_I-1\Big).
\]
The terms proportional to $m_I A_I$ therefore give $N\mu(f)/12$
and a constant. Inside the brackets, the constant combines with
the second derivative of the subtracted exponential to give
$N/12-N^2/4$. This proves \eqref{eq:G}.

Since $G_\pi(f)=\eps\bigl(M_2(f)-N\mu(f)/12\bigr)$, the sum is
independent of the resolution, and substituting
$W_f=N-2\alpha_{\min}(f)$ gives \eqref{eq:deltares}.
\end{proof}

Intersections of four or more components enter \eqref{eq:G}
through the boundary classes. To obtain the defect we need
in addition the least spectral number. When the log canonical
threshold is less than one it equals $\alpha_{\min}(f)$ and can
be read off the same resolution~\cite{Bud,Ste}. For $N=3$ the
question of Section~\ref{sec:questions} is whether
$G_\pi(f)\leq-\mu(f)\alpha_{\min}(f)/6$.

\subsection*{Comparison with the transverse formula}
Write $G(h)$ for the sum \eqref{eq:G} on any such resolution
of $h$, using the ambient dimension of $h$. For a Yomdin
perturbation we may compute this sum on resolutions of the
transverse germs, in one fewer variable. We need only the
relative second moment, so the width does not enter.

\begin{corollary}\label{cor:comparison}
For every $F_k$ of Section~\ref{sec:yomdin}, with no condition on
the least transverse exponents,
\begin{equation}\label{eq:comparison}
 G(F_k)-G(U_{N,d})
 =-k\sum_p G(g_p)+\frac{(-1)^Nk}{d(d+k)}\sum_p\BE_d(g_p).
\end{equation}
Here $G(U_{N,d})=(-1)^N N(d-1)^N/(6d)$, and
Proposition~\ref{prop:AC} expresses each $\BE_d(g_p)$ on the
same resolution as $G(g_p)$.
\end{corollary}
\begin{proof}
Subtract $N(\mu(F_k)-\mu(U_{N,d}))/12$ from both sides of
\eqref{eq:relative-second}. By \eqref{eq:mu} the first sum on
the right then becomes
\[
 k\sum_p\bigl(M_2(g_p)-(N-1)\mu_p/12\bigr)
       =(-1)^{N-2}k\sum_pG(g_p).
\]
By Theorem~\ref{th:global} the left-hand side becomes
$(-1)^{N-1}(G(F_k)-G(U_{N,d}))$. The minus sign in front of
the transverse sum comes from this change in ambient dimension.
Hertling's equality for the Fermat cone and \eqref{eq:deltares}
give the stated value of $G(U_{N,d})$.
\end{proof}

For the single transverse germ of the septic, $\mu_p=90$,
$\alpha_p=4/7$ and $\Delta(g_p)=0$, whence $G(g_p)=-60/7$.
Substituting in \eqref{eq:comparison} and using
\eqref{eq:character13}, we obtain
\[
 G(F)=\frac{864}{7}+\frac{60}{7}-\frac1{728}
      =132-\frac1{728}.
\]
For the septic Hertling's inequality is equivalent to $G(F)\geq132$.
The Fermat cone and the transverse germ together supply exactly
$132$, so the Bernoulli sum alone decides the inequality.
This comparison gives the total on the resolution of $F$. To
locate the constants on the resolution itself we shall need
the individual characters over the singular point of the
projective tangent cone (Section~\ref{sec:local-cancellation}).

\subsection{A smooth tangent cone}\label{sec:smooth-cone}
We can see the effect of the residue of the trivial character
on a single blowup.
Suppose $N\geq2$, $d\geq2$, and the degree-$d$ initial form of
$f$ defines a smooth hypersurface $B\subset\PP^{N-1}$. Blow up
the origin and take a chart with radial parameter $t$. The equation
of the strict transform restricts at $t=0$ to that of $B$, so along
$B$ its differential in the directions tangent to the exceptional
divisor is nonzero. Thus the two divisors meet transversely and
the blowup resolves the germ. The exceptional divisor has
multiplicity $d$ and the strict transform has multiplicity one.

Let $h$ be the hyperplane class and denote the coefficients of
the logarithmic Chern class of $(\PP^{N-1},B)$ by
$p_j=[h^j](1+h)^N/(1+dh)$, with $p_j=0$ for $j<0$.
On the exceptional divisor the residue along $B$ is
$\rho=\theta$ for $\theta>0$ and $\rho=1$ for $\theta=0$.
We obtain
\[
 A=p_{N-1},\quad T=(N-d)p_{N-2},\quad
 U_\theta=d(1/2-\rho)p_{N-2},\quad V_\theta=d^2 B_2(\rho)p_{N-3}.
\]
For $N=2$ the boundary consists of $d$ distinct points and
$V_\theta=0$ for dimensional reasons. In every dimension the
double strata have $m_I=1$ and empty boundary, so their total
contribution is $\chi(B)=dp_{N-2}$ by adjunction. On the exceptional
divisor, summing the first two powers of $k/d$ gives
\[
 \sum_\theta V_\theta=\tfrac d6p_{N-3},\qquad
 -2\sum_\theta a_\theta U_\theta=(d^2/6+1/3-d)p_{N-2}.
\]
Using the residue $1$ in place of $0$ at $\theta=0$ makes no
difference to the first sum, since $B_2(0)=B_2(1)$. In the
second sum, however, $-2a_0=1$, so the change of residue subtracts
$d p_{N-2}$. This cancels the entire contribution of the double
strata. Substitution in \eqref{eq:G} gives
\[
 G_\pi(f)=\frac{A+(d^2N+2d)p_{N-2}+d^2p_{N-3}}{6d}
       -\frac{N(3N-1)}{12}.
\]
Comparing coefficients in $(1+dh)\sum p_jh^j=(1+h)^N$ gives
$A+dp_{N-2}=N$ and $p_{N-2}+dp_{N-3}=\binom N2$. We find
\[
 G_\pi(f)=\frac{N(1-dA)}{6d}=(-1)^N\frac{N\mu(f)}{6d}.
\]
For the last equality we used the value of the character at zero,
$\mu(f)=(-1)^{N-1}(dA-1)=(d-1)^N$. By spectral constancy we
can compute the least spectral number on the smooth homogeneous
principal part, obtaining $\alpha_{\min}=N/d$~\cite{Ste,Var}.
The two terms of \eqref{eq:deltares} now cancel, and we recover
Hertling's equality.

\subsection{The quartic triangle cusp}\label{sec:triangle-resolution}
For the quartic triangle cusp $T=x^4+y^4+z^4-xyz$ all three sums
contribute to $M_2(T)$, and we can compute them on a resolution
with four exceptional divisors. Blow up the origin, adjoining
the ray $v_0=(1,1,1)$ to the coordinate rays $e_1,e_2,e_3$.
For $i=1,2,3$ in this order, subdivide the face
$\langle v_0,e_i\rangle$ at $v_i=v_0+e_i$. The fan has nine
smooth maximal cones, and on each of them the generators have
a common minimizing monomial.

The maximal compact Newton faces are the triangles joining
$(1,1,1)$ to two axial exponents. Since the exponent columns
on each triangle and on each of its faces are independent,
the face equation cuts the orbit torus transversely wherever
it has a solution. This resolves $T$ near the fibre over the
origin. The compact divisors $E_0,\ldots,E_3$ over the origin
have multiplicities $3,4,4,4$, respectively. Denote the strict
transform by $S$.

The coordinate divisors $D_{e_i}$ have multiplicity zero. On the
resulting threefold $X$ the divisor calculation of
Appendix~\ref{app:direct} gives
\[
 S\sim-3E_0-4(E_1+E_2+E_3),\qquad
 c(T_X(-\log B_X))=\frac{\prod_{i=1}^3(1+D_{e_i})}{1+S},
\]
where $B_X=E_0+E_1+E_2+E_3+S$. The divisor of $xyz$ is
$\sum_i D_{e_i}+3E_0+4\sum_{i=1}^3 E_i$, so $S\sim\sum_i D_{e_i}$.
It follows that $c_1(T_X(-\log B_X))=0$, and by logarithmic
adjunction the first logarithmic Chern class vanishes on each
of the four exceptional surfaces. Thus $T_I$ and $U_{I,\theta}$ both
vanish there. The other two degrees are
\[
\begin{array}{c|rrrr}
 I&E_0&E_1&E_2&E_3\\ \hline
 A_I&0&2&1&0\\
 \sum_\theta V_{I,\theta}&2&2/3&4/3&2
\end{array}
\]
On $E_0=\PP^2$ the three boundary lines have multiplicity four.
Each has self-intersection one and meets each of the others
once, so at phase zero we obtain $V=9/4-3/12=2$.
At each of the phases $1/3,2/3$ the same intersections give zero.

On the other three surfaces the self-intersections depend on
the order of the blowups. For $\{i,j,k\}=\{1,2,3\}$ the wall
$\langle v_0,v_i\rangle$ has relation $v_j+v_k=4v_0-v_i$,
and for $i<j$ the wall $\langle v_i,v_j\rangle$ has relation
$v_0+e_j=v_j$. Applying \eqref{eq:recurrence} in dimension
three, we find that the curve cut out by $E_0$ on $E_i$ has
square $-4$, while that cut out by $E_j$ has square $-1$ for
$j>i$ and zero for $j<i$.

To compute $S^2E_i$, write $(x_1,x_2,x_3)=(x,y,z)$.
The face equation on the orbit of $\langle e_i,v_i\rangle$
is $1+(x_j/x_k)^4=0$ and cuts out four points, since $x_j/x_k$
is a coordinate on the orbit. Whenever $\langle e_j,v_i\rangle$
or $\langle e_k,v_i\rangle$ occurs, the corresponding Newton face
is a vertex. Hence $S^2E_i=\sum_\ell SD_{e_\ell}E_i=4$.
On $E_i$ the curves cut out by $S$ and $E_0$ are disjoint,
and each meets both of the disjoint curves cut out by $E_j$
and $E_k$ once. Substitution in \eqref{eq:boundary} gives the
last three entries in the second row of the table.

Since $E_1\cap E_2$ and $E_1\cap E_3$ are disjoint,
$E_1\cap E_2\cap E_3=\varnothing$, and we also have
$S\cap E_0=\varnothing$. This gives nine double curves and
six triple points. Each double curve has two boundary points
and $A_I=0$. As each boundary multiplicity is coprime to $m_I$,
summing $2U_{I,\theta}$ over the phases gives $-1$ per boundary
point. At every triple point $m_I=1$. The single, double and
triple sums in \eqref{eq:G} are therefore $49/8,-18,12$,
respectively. We obtain
\[
 G_\pi(T)=49/8-18+12-2=-15/8,\qquad
 \mu(T)=4(2+1)-1=11 .
\]
The resolution thus gives $M_2(T)=33/12-15/8=7/8$. Taking
$W_T=1$ from \eqref{eq:triangle}, we recover the defect
$11/12-7/8=1/24$.

\section{Newton geometry and the septic}\label{sec:newt}

As $q=7+k$ varies, a single vertex of the Newton polyhedron of
$F_k$ moves along the $w$-axis. By \eqref{eq:septicB} the
coefficient of $q^{-1}$ in $M_2(F_k)$ is $-1/13$. We can read
off the two parts of this number from the polyhedron. The moving
vertex contributes $-1/6$ and a facet through it contributes $7/78$.

Projection of the facet along the axis gives the character of
order thirteen. In the dual fan its normal gives a divisor.
To compare these two descriptions we group the orbits on a
resolution according to the face on which their weight is least.
The sum over the fibre above the singular point is independent
of the subdivision. The part assigned to the divisor alone depends
on which other divisors meet it.

Jung, Kim, Saito and Yoon
(\href{https://arxiv.org/abs/1911.09465v6}{arXiv:1911.09465v6},
\S14, p.~25) computed the spectrum of the septic independently
using \textsc{Singular}. To make $F$ convenient they added $z^8$.
Since $w^8+z^8$ does not vanish at $[0:0:0:1]$,
Lemma~\ref{lem:prog} gives $\Sp_{F+z^8}(t)=\Sp_F(t)$.

\subsection{The Newton spectrum}\label{sec:newton-spectrum}
Let $f$ be a convenient Newton nondegenerate germ in $N$ variables.
Its Newton weight $\nu$ is the minimum of the linear forms taking
the value one on the respective compact facets.
For $J\subseteq\{1,\dots,N\}$ we count the lattice points of the
closed orthant $O_J=\mathbb R_{\geq0}^{\,J}$ by weight, writing
\[
 P_J(t)=\sum_{b\in O_J\cap\Z^N}t^{\nu(b)}.
\]
In our convention for the shift, the local Newton spectrum theorem gives
\begin{equation}\label{eq:newton}
 \Sp_f(t)=\sum_{J}(-1)^{N-|J|}(1-t)^{|J|}P_J(t).
\end{equation}
To obtain the closed-face formula of \cite[Theorems 7 and 8]{AS}
from this one, partition $O_J$ into the relative interiors of its
coordinate orthants $O_K$. The Euler relation for the links in
the Newton subdivision of $O_K$ expresses the indicator of its
relative interior as a sum of indicators of closed cones $\sigma$
with coefficients $(-1)^{|K|-\dim\sigma}$. If $I$ is the smallest
coordinate support of a cone, its coefficient in the decomposition
of $O_J$ is therefore
$\sum_{I\subseteq K\subseteq J}(-1)^{|K|-\dim\sigma}$.
This vanishes unless $J=I$, in which case the cone occurs in the
spectrum with coefficient $(-1)^{N-\dim\sigma}(1-t)^{|I|}$.

Triangulating each cone without introducing new rays reduces
the calculation to a simplicial cone $\sigma$ on which $\nu$ is
linear. Choose an integral vector $v_i$ of Newton weight one on
each of its $r$ rays and form the half-open box
\[
 \Pi=\left\{\textstyle\sum_i t_i v_i:0\leq t_i<1\right\}.
\]
Taking the fractional parts of the coefficients expresses each
lattice point of $\sigma$ uniquely as $b+\sum_i n_i v_i$, with
$b\in\Pi\cap\Z^N$ and $n_i\in\Z_{\geq0}$. Its weight is
$\nu(b)+\sum_i n_i$, so the series of the cone is
$\sum_{b\in\Pi\cap\Z^N}t^{\nu(b)}/(1-t)^r$. In particular the
vectors $v_i$ need not be primitive.

In an orthant of dimension $j$ the sum over the box enters
\eqref{eq:newton} with the factor $(1-t)^{j-r}$ up to sign.
Only the cases $j-r=0,1,2$ can therefore contribute to the
second derivative at $t=1$. Appendix~\ref{app:cert} gives the
enumeration.

\subsection{Facets and nondegeneracy}\label{sec:septic-cones}

We add $z^M$ to make $F_k$ convenient and allow $q$ and $M$ to
vary independently in the lattice sums.
For $q\geq8$ and $M\geq9$ the exponent vectors are
\[
\begin{array}{lll}
 A=(7,0,0,0),& B=(0,7,0,0),& C=(1,0,6,0),\\
 D=(0,5,1,1),& E=(3,1,0,3),& P=(0,0,0,q),\quad Q=(0,0,M,0).
\end{array}
\]
The incidence of the vertices with the compact facets is the
same throughout this range, as one sees from the supporting
forms below. We put $u=1/q$ and $v=1/M$.
\[
\begin{array}{cl}
\toprule
\text{facet}&\text{linear form (coefficient vector)}\\
\midrule
 ABCDE &(1,1,1,1)/7\\
 ACEP &(1/7,\,4/7-3u,\,1/7,\,u)\\
 BDEP &(2/7-u,\,1/7,\,2/7-u,\,u)\\
 CDEP &((25-84u)/91,\,(16-21u)/91,\,(11+14u)/91,\,u)\\
 BCDQ &(1-6v,\,1/7,\,v,\,2/7-v)\\
 CDPQ &(1-6v,\,(1-v-u)/5,\,v,\,u)\\
\bottomrule
\end{array}
\]
Each form has positive coefficients and takes the value one at the
vertices listed beside it. Substitution at the other vertices gives
values greater than one, by the positivity of $1-7u$, $1-7v$,
$2-7u-7v$ and $11+14u-91v$. Indeed, the last expression is at
least $11-91/9=8/9$, and $2-7u-7v\geq2-7/8-7/9>0$.

It suffices now to show that the cones over the listed facets
cover the orthant. The affine relation $-A+4B+C-6D+2E=0$
divides the circuit $ABCDE$ into the two simplices $BCDE,ABCE$
meeting along $BCE$. Intersect the cones with the unit simplex
by dividing each generator by the sum of its coordinates.
For the seven cones
\begin{equation}\label{eq:seven}
 BCDE,\ ABCE,\ ACEP,\ BDEP,\ CDEP,\ BCDQ,\ CDPQ
\end{equation}
the volumes of the sections, as fractions of the volume of the
coordinate simplex, are respectively
\[
 (3,18,6,3,13,1,5)/49 .
\]
Each fraction is the absolute determinant of the four normalized
columns. By the supporting forms and the subdivision of the
circuit the interiors are disjoint, and the fractions add up to
one. This proves the covering.

On any simplicial face the exponent columns are independent,
so the logarithmic derivatives of the face polynomial cannot
vanish simultaneously on the torus. This settles nondegeneracy
except on the circuit itself. But at a critical point
of the circuit polynomial all five monomials would vanish by
the calculation at the beginning of Section~\ref{sec:septic-model},
and no such point lies on the torus.

The diagonal point $(7/4)\one$ belongs to the Newton boundary,
for it is the convex combination $(C+D+2E)/4$. For any positive ray
vector $v'$ the least weight $m(v')$ of the seven monomials
therefore satisfies $m(v')\leq (7/4)\sum v'_i$, with equality
on $(1,1,1,1)$. By nondegeneracy a regular
subdivision gives a log resolution, and since the strict transform
has multiplicity one, the log canonical threshold is $4/7$.
Being less than one, it equals the least spectral
number~\cite{Bud,Ste}. This gives the width $20/7$ independently
of the transverse calculation.

\subsection{The character of order thirteen}\label{sec:character-thirteen}
To find the coefficient of $q^{-1}$ in the second moment we
need only consider cones containing $P$, since these alone
depend on $q$. Suppose first that the cone has full dimension
in $O_J$. Project along the $w$-axis, writing $B_0$ for the
square matrix whose columns are the projections of the other
generators and $r_0$ for the row of their original $w$-coordinates.
The coefficients giving lattice points after projection form,
modulo $\Z$, the group
\[
 \Gamma=B_0^{-1}\Z^{j-1}/\Z^{j-1}.
\]
Fix a representative $s$ with coordinates in $[0,1)$. The
$w$-coordinate is integral precisely when the coefficient of $P$
in the box is $(l+\beta)/q$, $0\leq l<q$, where $\beta=\{-r_0s\}$.
An integral phase gives the endpoint $0$ in our box. Either
endpoint gives the same correction since $B_2(0)=B_2(1)$.

In the sum of the squares of these coefficients over $l$ the
coefficient of $q^{-1}$ is $B_2(\beta)$. To sum over
the projected box we need only the order $h=|\Gamma|$ of the
group and the order $b$ of the image of its character
$s\mapsto-r_0s\bmod 1$. Indeed, each phase $a/b$, $0\leq a<b$,
occurs $h/b$ times, so that the sum is
$(h/b)\sum_{a=0}^{b-1}B_2(a/b)=h/(6b^2)$.

If the cone has lower dimension in its coordinate orthant, at
least one derivative must fall on the vanishing factor for the
term to contribute. We then need only the zeroth and first
moments of the axial coefficient, neither of which contains a
term in $q^{-1}$.

Among the cones of \eqref{eq:seven} and their faces, those which
contain $P$ and have full dimension in their coordinate orthants
are $P$, $CDEP$ and the following six pairs.
\[
 \begin{array}{lll}
   (QP,CQP)&(DQP,CDQP)&(AP,AEP)\\
   (BP,BDP)&(BEP,BDEP)&(ACP,ACEP)
 \end{array}
\]
In each pair the extra generator has entry one in the only new
coordinate. At a lattice point of the half-open box its coefficient
is therefore integral, hence zero. The boxes give identical
weighted sums with opposite signs in \eqref{eq:newton}. They
cancel before we take the second moment.

We need only $P$ and $CDEP$. For the ray $P$ the projected
group is trivial and the sign negative, giving $-B_2(0)=-1/6$.

Projecting the other three generators of $CDEP$ gives
\[
 B_0=\begin{pmatrix}1&0&3\\0&5&1\\6&1&0\end{pmatrix},
 \qquad r_0=(0,1,3),\qquad
 r_0B_0^{-1}=(12,3,-2)/13 .
\]
The determinant has absolute value $91$, and the character has
image of order $13$. Its kernel therefore has order $7$, so each
of the thirteen phases occurs seven times. We can identify the
character itself, up to inversion, with that of
Section~\ref{sec:septic-model}. The transverse exponent row
$(25,16,11)/13$ differs from $r_0B_0^{-1}$ by $(1,1,1)$,
which takes integral values on the projected lattice, and the
weight of $dx\wedge dy\wedge dz$ adds $52/13$, again an integer.

Thus $CDEP$ gives the seven regular representations and $P$
subtracts the line of constants. We recover
\[
      [q^{-1}]M_2=\frac{91}{6\cdot13^2}-\frac16
                 =\frac7{78}-\frac16=-\frac1{13}.
\]

The agreement of the two rows modulo $\Z^3$ follows from
homogeneity. Suppose more generally that $B_0$ consists of
the columns of a transverse invertible face of a degree-$d$
cone, with normalized weight row $v_0$ satisfying
$v_0B_0=\one^t$. Before projection the coordinates of each
exponent column add up to $d$, whence
$r_0=d\one^t-\one^t B_0$, with the two rows of ones of the
appropriate lengths. Multiplying on the right gives
$r_0B_0^{-1}=dv_0-\one^t$. If the least exponents agree,
then $d\sum_i (v_0)_i=N$ is integral and the volume form too
is invariant.

The same weights occur in the normal to $CDEP$. Multiplying the
supporting form by $91q$ and writing $q=7+k$ gives the integral
normal vector
\[
      (91,91,91,91)+k(25,16,11,0).
\]
Division by $\gcd(91,k)$ gives the primitive generator of the
corresponding ray of the dual fan. Its value on the facet,
$91q/\gcd(91,k)$, is the multiplicity of the associated divisor.
For $k=1$ this is $7\cdot13\cdot8=728$.

\subsection{The absolute second moment}
For the linear and constant terms we use the finite sums and
interpolation of Appendix~\ref{app:cert}. Applied to the
convenient polynomial with $q\geq8$, $M\geq9$, these give
\begin{equation}\label{eq:absolute}
 \mu=666+90q,\qquad
 \mu\Var=\frac{5\mu}{21}+\frac1{91}-\frac1{13q}.
\end{equation}
Both expressions are independent of $M$. For fixed $q$, finite
right determinacy gives a change of coordinates taking $F_k+z^M$
to $F_k$ for large $M$. Thus the defect is $1/(13q)-1/91$,
as in \eqref{eq:septicB}.

\subsection{Cancellation over the singular point}\label{sec:local-cancellation}

The projection which gave the coefficient of $q^{-1}$ also
gives the progressions of length $q$. Their endpoints depend
on the base $CDE$ of the pyramid, which is independent of $q$.

Return to $F_k$ without the auxiliary term $z^M$ and blow up the
origin. In the chart $w=t$, $(x,y,z)=t(u,v,s)$ the point
$p=[0:0:0:1]$ is the origin and the pullback of $F_k$ is
\[
 \varphi=t^7(h+t^k),\qquad
 h=u^7+v^7+us^6+v^5s+u^3v .
\]
The first three coordinates of an exponent vector are unchanged
and the last is replaced by its total degree. In particular
$A,\ldots,E$ now have height seven and $P$ has height $q$.

Project the half-open box of $CDEP$ by forgetting the exponent
$\ell$ of $t$. Above the origin we find just the lattice points
of the box of $P$ (Figure~\ref{fig:column}). The vertex cancels
this whole column. We shall see that this is how the constants
drop out of the transverse cohomology.

\begin{figure}[ht]
\begin{minipage}[c]{.45\linewidth}
\centering
\begin{tikzpicture}[x=33pt,y=4.3pt,font=\footnotesize]
  \fill[black!5] (0,0)--(3.5,14)--(3.5,22)--(0,8)--cycle;
  \draw[->,thin] (-.15,0)--(4.02,0) node[right] {$r$};
  \draw[->,thin] (0,-1)--(0,23.6) node[above] {$\ell$};
  \foreach \r in {1,2,3}{
    \draw[black!35,thin,densely dotted] (\r,0)--(\r,{4*\r});
    \draw[black!35,thin] (\r,{4*\r})--(\r,{4*\r+8});
    \draw (\r,0)--(\r,-.55) node[below=1pt] {$\r$};
  }
  \draw[semithick] (0,8)--(0,0)--(3.5,14);
  \draw[thin,dashed] (0,8)--(3.5,22)--(3.5,14);
  \foreach \r in {0,1,2,3}{
    \foreach \j in {0,...,7}{
      \ifnum\r=0
        \fill[blue!40!black] (0,\j) ++(-1.4pt,-1.4pt) rectangle ++(2.8pt,2.8pt);
      \else
        \fill (\r,{4*\r+\j}) circle[radius=1.15pt];
      \fi
    }
    \draw[thin,fill=white] (\r,{4*\r+8}) circle[radius=1.45pt];
  }
  \node[left=2pt] at (0,8) {$P$};
  \node[below=3pt] at (0,0) {$0$};
\end{tikzpicture}
\end{minipage}\hfill
\begin{minipage}[c]{.53\linewidth}
\setlength{\captionindent}{0pt}
\setlength{\abovecaptionskip}{0pt}
\caption{\label{fig:column}The diagonal section $(r,r,r,\ell)$
of the box of $CDEP$ for $q=8$. Since
$(C+D+2E)/7=(1,1,1,4)$, it is given by
\[
  0\le r<7/2,\qquad 4r\le\ell<4r+8.
\]
The squares mark the lattice points of the box of $P$.
The open circles are excluded.}
\end{minipage}
\end{figure}

Consider any resolution factoring through this blowup. An open
stratum may meet the fibre over $p$ without lying in it. If we
intersect the strata with this fibre and add their contributions
to the nearby cycles, proper base change gives the nearby cycles
of $\varphi$ at $p$. Thus the sum over the fibre is independent
of the subdivision, although the contribution of an individual
divisor may change.

Write $\mathcal H_\varphi(y)$ for the alternating Hodge character
of the Milnor fibre, including the constants. A class of Hodge
degree $i$ and phase $\theta$ in cohomological degree $j$
contributes $(-1)^j y^{i+\theta}$, so at an isolated critical point
in $n$ variables spectral symmetry gives
$\mathcal H_\varphi=1+(-1)^{n-1}\Sp_\varphi$.
The critical point of $t^7(h+t^k)$ is not isolated. We can,
however, express its character in terms of the spectrum of $h$.

\begin{proposition}\label{prop:local-cancellation}
Let $h:(\C^{N-1},0)\to(\C,0)$ have an isolated critical point.
Suppose $h$ is Newton nondegenerate and its compact faces are
simplices. Put
$\varphi=t^d(h+t^k)$, $q=d+k$, with $d,k$ positive integers. Then
\begin{equation}\label{eq:local-character}
 \mathcal H_\varphi(y)=1-y+(-1)^{N-1}
           \sum_{a\in\Sp(h)} L_q(a),
\end{equation}
where the variable in Lemma~\ref{lem:prog} is now $y$.
\end{proposition}

\begin{proof}
For a compact face $\sigma$ with vertices $v_1,\ldots,v_{r_\sigma}$
let $s_\sigma$ count the coordinates occurring in its monomials,
and let $B_\sigma(y)$ be the sum of $y^{\sum_i b_i}$ over the
lattice points $\sum_i b_i v_i$ of its half-open box, $0\leq b_i<1$.
In these conventions Saito's descent formula
\cite[Theorem~1 and Corollary~1]{SaiDescent} reads
\begin{equation}\label{eq:face-descent}
 \mathcal H_h(y)=\sum_{\sigma\ne\varnothing}
       (-1)^{r_\sigma-1}(1-y)^{s_\sigma-r_\sigma} B_\sigma(y).
\end{equation}
The sum extends over the compact faces. The open boxes of the
subfaces, including the origin for the empty face, partition the
half-open box. In Saito's notation $\mathcal H_f=1+(-1)^{n-1}\Sp'_f$
for a germ in $n$ variables, and the empty face in the outer sum
cancels the $1$. Since \eqref{eq:face-descent} holds also at
nonisolated critical points, it applies to both $h$ and $\varphi$.
Appendix~\ref{app:direct} explains how subdivision gives the
power of $1-y$ in \eqref{eq:face-descent}.

Each $\sigma$ gives two compact faces of $\varphi$, its lift
$\bar\sigma$ to height $d$ and the pyramid $\bar\sigma P$ with
vertex $P=(0,\ldots,0,q)$. Together with the vertex $P$ these
exhaust the compact faces. Indeed, fix positive weights on the
first $N-1$ variables. According as the minimum weight of $h$
is less than, equal to or greater than $k$ times the weight of
$t$, we obtain the lift, the pyramid or the vertex. All these
faces are simplices. Nondegeneracy on a lift follows from that
of the original face, and on a pyramid the face polynomial
divided by $t^d$ has nonzero derivative in the $t$ direction.

A point of the box of $\sigma$ of weight $a=\sum_i b_i$ lifts
to the box of $\bar\sigma$ precisely when $da$ is integral.
In the pyramid the coefficient $b$ of $P$ must satisfy
$da+qb\in\Z$, so its possible values are
\[
                  b=\frac{j+\{-da\}}q,\qquad 0\leq j<q .
\]
The lift adds one coordinate to the support, and the pyramid
has the same support as the lift but one more vertex. On taking
out the common factor $(-1)^{r_\sigma}(1-y)^{s_\sigma-r_\sigma}$,
the two faces together give
\[
 \sum_{j=0}^{q-1}y^{a+(j+\{-da\})/q}
           -(1-y)\mathbf1_{da\in\Z}\,y^a=L_q(a).
\]
When $da$ is integral, it is the base of the pyramid which
replaces the left endpoint of the progression by the right one.

Extend $y^a\mapsto L_q(a)$ by linearity to an operator
$\mathcal L_q$. Since $\mathcal L_q$ commutes with integral
shifts, the paired faces together contribute
$-\mathcal L_q\mathcal H_h$. The vertex $P$ contributes
$\sum_{j=0}^{q-1}y^{j/q}=1-y+L_q(0)$, where
$L_q(0)=\mathcal L_q(1)$. On substituting
$\mathcal H_h=1+(-1)^{N-2}\Sp_h$ we obtain
\eqref{eq:local-character}.
\end{proof}

For the septic, project $A,\ldots,E$ along the last axis,
keeping the letters for their images. The compact facets of $h$
are the triangles $ACE,BDE,CDE$, with supporting forms
$(1,4,1)/7$, $(2,1,2)/7$ and $(25,16,11)/91$. To see that
the list is complete, let $\nu$ support any compact face of $h$
at value one. In the original exponent coordinates the form
$(k\nu(X,Y,Z)+X+Y+Z+W)/q$ supports the lift of this face
joined to $P$. Its value at $Q$ exceeds one for large $M$.
The list in Section~\ref{sec:septic-cones} now suffices, since
the only vertices of $CDPQ$ other than $P,Q$ are $C,D$.
The exponent columns of each triangle are independent, so $h$
is nondegenerate. Of the fifteen nonempty faces of these triangles
fourteen cancel in pairs.
\[
\begin{array}{c|ccccccc}
 \text{base}&A&AC&B&BE&C&D&E\\
 \text{pyramid}&AE&ACE&BD&BDE&CD&DE&CE\\
 \text{linear form}&Y&Y&Z&Z&Z-6X&Y-5Z&X-3Y
\end{array}
\]
In each pair the second face has one more vertex and one more
coordinate in its support. In exponent coordinates $X,Y,Z$ the
indicated integral form vanishes on the base and takes the value
one on the new vertex. It therefore gives the coefficient of
this vertex, which must be zero at every lattice point of the
half-open box. The boxes agree and the signs in
\eqref{eq:face-descent} are opposite.

Thus only the projected triangle $CDE$ contributes to $\mathcal H_h$.
The same forms give seven pairs at height seven and seven more
on adjoining $P$. Of the thirty-one compact faces of $\varphi$
only three now contribute. Using the letters for the lifted
vertices we find
\begin{equation}\label{eq:three-faces}
 \mathcal H_\varphi=B_P+(1-y)B_{CDE}-B_{CDEP}.
\end{equation}
The constant functions correspond to the origin of the projected
box. Indeed, the polynomial of this box is $\mathcal H_h=1+\Sp_g$,
since $h$ and $g$ have the same spectrum. Above the origin the
lattice points of the pyramid box form the whole box of $P$.
Their contribution $-B_P$ cancels the first term of
\eqref{eq:three-faces}, leaving $1-y$ from the origin of the
base. This is how the constants of the transverse Milnor fibre
are excluded from the progressions in \eqref{eq:local-character}.

The signs of the vertex and pyramid are reversed when we pass
from the nearby character of $F_k$ to its spectrum, since
$\mathcal H_{F_k}=1-\Sp_{F_k}$. Thus in the coefficient of
$q^{-1}$ in $M_2(F_k)$ the vertex gives $-1/6$ and the pyramid
$7/78$, as in Section~\ref{sec:character-thirteen}. The base
has a different function. Whenever $7a$ is integral it replaces
$a$ by $a+1$ at one end of a progression.

To pass from the character to the sum \eqref{eq:G} we apply
\[
 \mathcal D R=\left.\left((y\partial_y-2)^2-\tfrac13\right)
                      R(y)\right|_{y=1}.
\]
By Theorem~\ref{th:global},
$G_\pi(F_k)=\mathcal D(\mathcal H_{F_k}-1)$. Here the $1$ which
we subtract is the character of the constants on the Milnor
fibre of $F_k$ itself. For the contribution over $p$ put
$G_p(q)=\mathcal D\mathcal H_\varphi$. Then \eqref{eq:local-character}
gives
\begin{equation}\label{eq:local-G}
 G_p(q)=3+30q-\sum_{a\in\Sp_g} S_q(a)
       =\frac{11}{13}+\frac{60q}{7}+\frac1{13q}.
\end{equation}
We have $\mathcal D(1-y)=3$. The $90$ progressions enter
with a minus sign, so the term $-1/3$ in $\mathcal D$ contributes
$30q$. In $\sum_a S_q(a)$ the coefficient of $q$ is
$M_2(g)+90/12=150/7$, that of $q^{-1}$ is $\BE_7(g)=-1/13$
and the constant term is $28/13$ (Appendix~\ref{app:direct}).

For $q=8$ the contributions of the vertex, the base and the
pyramid in \eqref{eq:three-faces} give, in that order,
\[
 G_p(8)=\frac{841}{48}+3+\frac{213623}{4368}
       =\frac{50543}{728}.
\]
In particular the first number is $\mathcal D(1+y^{1/8}+\cdots+y^{7/8})$,
the contribution of the eight roots of unity.

Away from $p$ the total transform already has normal crossings
on the first blowup. The cyclic cover of the complement of the
tangent cone in $\PP^3$ is given by $H=1$, and over the smooth
part of the tangent cone the covering has degree one. Both
contributions are independent of $q$. Their sum under $\mathcal D$,
after subtraction of the constants, is $438/7$. We compute it in
Appendix~\ref{app:direct} on the resolution of
Section~\ref{sec:direct}. Consequently
\[
 G_\pi(F_k)=\frac{438}{7}+G_p(q)
   =\frac{2\mu(F_k)}{21}+\frac1{13}\left(\frac1q-\frac17\right).
\]
All dependence on $q$ comes from the fibre over $p$. Since
$\alpha_{\min}=4/7$, Hertling's inequality would give
$G_\pi(F_k)\geq 2\mu(F_k)/21$. At $q=8$ the difference between
the two sides is $1/(13\cdot8)-1/(13\cdot7)=-1/728$.

\subsection{The divisor and the fibre on a toric resolution}\label{sec:direct}

For $k=1$ the strict transform $h+t=0$ is smooth at $p$ but
tangent there to the exceptional divisor $t=0$. Give $(u,v,s,t)$
weights $(25,16,11,91)$. Then $us^6,v^5s,u^3v,t$ have weight
$91$, whereas $u^7,v^7$ have weights $175,112$. The corresponding
valuation of $t^7(h+t)$ is $7\cdot91+91=728$.
In the original coordinates its vector is the normal to $CDEP$,
\[
 (25+91,16+91,11+91,91)=(116,107,102,91).
\]
The normal cone of the base $CDE$ in the blowup chart is spanned
by $(0,0,0,1)$ and $(25,16,11,91)$. On the toric variety of the
normal fan the endpoint correction thus comes from the intersection
of the first exceptional divisor with the divisor of multiplicity $728$.

Why do the single, double and triple sums in \eqref{eq:G} nearly
cancel? Even the eight roots of unity of
Section~\ref{sec:local-cancellation} give large terms when we
separate the orbits according to the number of components meeting
along them. On the resolution below the orbits over $p$ with
$w^8$ as sole minimizing monomial give
\[
             \frac{45241}{48}-3389+2464=\frac{841}{48}.
\]
The cancellation already takes place in the Hodge character.
For a fixed Newton face and a fixed set of rays of multiplicity
zero, increasing the dimension of a cone by one has two effects.
We lose a torus factor $y-1$ in the orbit and gain a crossing
factor $1-y$ in the nearby cycles. Thus only the sign changes
in the contribution of the cone (Appendix~\ref{app:direct},
\eqref{eq:local-orbit}).

For instance, take the cones over $p$ with sole minimizing
monomial $w^8$ and with the $z$-ray as their only ray of
multiplicity zero. There are $104$ of dimension four, $168$
of dimension three and $64$ of dimension two. Together they give
\[
                  (104-168+64)(1-y)^2 B_P=0 .
\]

\begin{proposition}\label{prop:direct}
On the smooth toric resolution below, the contributions to \eqref{eq:G} from single, double and triple strata, respectively, are
\[
 \frac{2432245}{2184},\qquad -3242,\qquad 2264.
\]
Including the constant term gives $G_\pi(F)=96095/728=132-1/728$. The same resolution gives $\mu(F)=1386$ and $\alpha_{\min}(F)=4/7$. Consequently $M_2(F)=330+1/728$ and $\Delta(F)=-1/728$.
\end{proposition}

\begin{proof}
For the six exponents $\mathcal A$ of $F$ put
$m(v)=\min_{a\in\mathcal A}\langle v,a\rangle$. We refine the
common domains of linearity of $m(v)$ and $\min_i v_i$ in the
positive orthant as in Appendix~\ref{app:direct}. The second
function ensures that $\pi:X\to\C^4$ factors through the blowup
of the origin.

The resulting smooth fan has $195$ rays and $658$ maximal
unimodular cones. The $169$ rays with all coordinates positive
give the compact invariant divisors over the origin. Since the
four coordinate rays alone have multiplicity zero, every new ray
has centre in $F^{-1}(0)$. A coordinate face is simplicial, so
any proper subdivision of it requires a new ray. The modification
is therefore an isomorphism off $F^{-1}(0)$.

On an orbit over the origin the equation of the strict
transform $S$ restricts, up to a unit, to the polynomial of a
compact face. Fix a positive weight exposing this face. For
sufficiently large $M$ the weight of $z^M$ exceeds the minimum,
so the same face occurs for $F+z^M$. By Section~\ref{sec:septic-cones}
its polynomial has nonzero differential wherever it vanishes on
the torus. After division by the common monomial in the unimodular
chart, the face polynomial depends only on the orbit coordinates.
Thus $S$ meets the orbit transversely and has simple normal
crossings with the full toric boundary near the fibre, even
along the four divisors of multiplicity zero.

For the reduced union $B_X$ of $S$ and the invariant divisors
of positive multiplicity we have, near the fibre,
\begin{equation}\label{eq:toricdata}
 S\sim-\sum_v m(v)D_v,\qquad
 C:=c(T_X(-\log B_X))=\frac{\prod_{m(v)=0}(1+D_v)}{1+S}.
\end{equation}
The first relation comes from $F\circ\pi$. For the full toric
boundary the logarithmic tangent bundle is trivial. Removing the components of multiplicity zero
introduces the factors $1+D_v$ in the numerator, and adjoining
$S$ gives the denominator~\cite{Fulton}. On a crossing $E_I$ the
logarithmic normal directions to the components in $I$ are
trivial, so that $c(T_{E_I}(-\log B_I))=C|_{E_I}$.

Put $D_S=S$, $m_S=1$, $e=4-|I|$ and $C_h=[C]_h$. Before summing
over characters we compute $A_I,T_I$ and the integer degrees
\begin{equation}\label{eq:integerdegrees}
 L_{Ij}=\int_{E_I}D_j C_{e-1},\qquad
 Q_{Ijh}=\int_{E_I}D_jD_h C_{e-2}\qquad(j,h\notin I).
\end{equation}
The boundary indices range over $S$ and the invariant divisors
of positive multiplicity outside $I$. We add the degrees on the
components of $E_I$. The pullback of the first exceptional divisor
is supported on the compact invariant divisors, so the strata over
the origin are precisely those with such a divisor in $I$. We take
the degree on it, intersecting there with the other factors of
$\prod_{i\in I}D_i$.

Appendix~\ref{app:direct} computes the degrees by divisor relations
and by localization, and checks the Euler characteristics by
Newton faces. Only three single strata have $A_v\ne0$.
\[
\begin{array}{crrrr}
\toprule
 v&m(v)&A_v&T_v&\text{single contribution}\\
\midrule
 (1,1,1,1)&7&-95&-43&-625/21\\
 (2,2,1,1)&8&1&-12&25/48\\
 (116,107,102,91)&728&-1&-1&292247/4368\\
\bottomrule
\end{array}
\]
The first row corresponds to the ordinary exceptional divisor.
Since $\sum_v m(v)A_v=-665+8-728=-1385$, the formula of order
zero gives $\mu(F)=1-\sum_v m(v)A_v=1386$. At order two even
divisors with $A_v=0$ may contribute through their boundary
and tangent classes.

Summing first by the number of components in $I$ and including
the constant in \eqref{eq:G} gives, by the table in
Appendix~\ref{app:direct},
\[
 G_\pi(F)=\frac{2432245}{2184}-3242+2264-\frac{11}{3}
         =\frac{96095}{728}.
\]
Using the diagonal point $(C+D+2E)/4=(7/4)\one$ as in
Section~\ref{sec:septic-cones}, we find that the ray $(1,1,1,1)$
attains the minimum $4/7$. Hence $W_F=20/7$, and
Theorem~\ref{th:global} gives $M_2(F)=462-G_\pi(F)=330+1/728$.
\end{proof}

The open stratum of multiplicity $728$ meets orbits of several
Newton faces. Its contribution exceeds that of $CDEP$ by
$292247/4368-213623/4368=18$.

To recover the fibre over $p$ we must include twenty orbits
in strata extending beyond it. Their character $y^2 B_P$ gives
the correction $-23/48$, so that
\[
        \frac{4677719}{4368}-3035+2034-\frac{23}{48}
           =\frac{50543}{728}=G_p(8).
\]
Among the strata whose invariant closures map to $p$, omitting
the single term of multiplicity $728$ leaves $1004-3035+2034=3$.
The whole sum comes from the base of the pyramid, through
$(1-y)B_{CDE}$ (Appendix~\ref{app:direct}).

\clearpage
\section{The spectrum and modularity}\label{sec:return-circle}

\subsection{From the circle to the line}\label{sec:nearest}
What do we lose by taking exponents modulo integers?
In $(1-y)B_{CDE}$ of \eqref{eq:three-faces} the terms $y^a$ and
$-y^{a+1}$ cancel on the circle, yet contribute
$(a-2)^2-(a-1)^2=3-2a$ to the second moment about two.
The six nonzero exponents of the box cancel in pairs $a,3-a$
(Appendix~\ref{app:direct}). The origin contributes three.

Compare the septic $F$ with the Fermat cone $U=U_{4,7}$.
Write $e(a)=\exp(2\pi i a)$, let $[\zeta]$ denote the character of
$\Z$ taking $1$ to $\zeta$ and put $R_n=\sum_{\zeta^n=1}[\zeta]$.
On passing to the circle by $\rho\colon y^a\mapsto[e(a)]$ we obtain
\begin{equation}\label{eq:septic-phases}
       \rho\big(y^{-2}(\Sp_F(y)-\Sp_U(y))\big)
                   =R_{728}-R_8-90R_7 .
\end{equation}
By spectral symmetry we may invert the eigenvalues, so this is the
difference of the monodromy characters.

Here $-R_8$ comes from the constants. Since $25,16,11$ are prime
to $91$, the group generated by $T$ acts freely on the transverse
Milnor fibre $M$. As in Section~\ref{sec:septic-model}, $H^2(M)$
has character $R_{91}-\one$. For each spectral number $a$ of $g$
the progression $L_8(a)$ of Lemma~\ref{lem:prog} gives the eight
roots of $X^8=e(a)$. Taking eighth roots thus gives $R_{728}-R_8$,
and each of the ninety progressions $L_7(a)$ we subtract gives $R_7$.

One way of lifting the phases back to the line is to take their
representatives nearest to zero. By \eqref{eq:phase-circle} the
contribution of $R_n$ to the sum of squares is then
\[
 s_n=\sum_{j=0}^{n-1}\operatorname{dist}(j/n,\Z)^2
    =\begin{cases}
       n/12+1/(6n),&n\ \text{even},\\
       n/12-1/(12n),&n\ \text{odd}.
     \end{cases}
\]
The two choices at a half-integer give the same square.
Compare this prescription with the lifts given by the Hodge
filtration. For the difference of the spectra we find, respectively,
\[
 \begin{aligned}
  s_{728}-s_8-90s_7&=\frac{6225}{728},\\
  M_2(F)-M_2(U)&=330+\frac1{728}-1296\cdot\frac5{21}
                  =\frac{15601}{728}.
 \end{aligned}
\]
For each choice of lifts sum $y^c=e(cz)$ over the exponents $c$
with their signed multiplicities. For integral $z$ both sums give
the same difference of traces of powers of monodromy. Yet their
second derivatives at zero with respect to $2\pi i z$ differ by
$1172/91$, the larger value coming from the Hodge filtration.

\subsection{The elliptic genus and Hertling's equality}\label{sec:elliptic-heat}
The traces of powers of the monodromy do not distinguish these
two lifts. What then determines the second derivative at zero?
For a weighted homogeneous germ the transformation law of the
elliptic genus gives it in terms of the index and the Milnor number.

Put $q=e(\tau)$, $\operatorname{Im}\tau>0$, $s=2\pi iz$ and $D_z=(2\pi i)^{-1}\partial_z$.
The series $Q$ in the proof of Theorem~\ref{th:LW} is the constant term of the
characteristic series of the elliptic genus,
\[
 Q_\tau(x,z)=x\frac{\vartheta_1(\tau,x/(2\pi i)-z)}
                       {\vartheta_1(\tau,x/(2\pi i))},\qquad
 [q^0]Q_\tau(x,z)=x\frac{\sinh((x-s)/2)}{\sinh(x/2)}=Q(x,s).
\]
At $x=0$ this constant term is the crossing factor in \eqref{eq:resolution}.
Substituting $x=w_i s$ for the weights of Section~\ref{sec:weighted-equality}
gives the elliptic genus of Witten and Kawai--Yamada--Yang~\cite{Wit,KYY},
\begin{equation}\label{eq:weighted-genus}
 J_w(\tau,z)=\prod_{i=1}^N\frac{-Q_\tau(w_i s,z)}{w_i s}
   =\prod_{i=1}^N\frac{\vartheta_1(\tau,(1-w_i)z)}{\vartheta_1(\tau,w_i z)}.
\end{equation}

Can we prescribe both the constant term of a scalar genus and its index?
We use the quadratic charge sum rule of Aharony, Yankielowicz and
Schellekens~\cite{AYS}. For weak Jacobi forms see
Gritsenko~\cite[Lemma~1.10]{Gri}. No translation law in $z$ is needed.

\begin{proposition}\label{prop:scalar-obstruction}
Let $\phi(\tau,z)$ be holomorphic near $z=0$ for each $\tau$ in
the upper half-plane and suppose that
\begin{equation}\label{eq:scalar-law}
 \phi\left(\gamma\tau,\frac z{C\tau+D}\right)
   =e\left(\frac{mCz^2}{C\tau+D}\right)\phi(\tau,z),
 \qquad
 \gamma=\begin{pmatrix}A&B\\C&D\end{pmatrix}\in\mathrm{SL}_2(\Z).
\end{equation}
Suppose that $\phi(\tau,0)$ and
$(D_z^2\phi)(\tau,0)$ are holomorphic in the upper half-plane and
at infinity, with constant terms $\mu(f)$ and $M_2(f)$, respectively.
Then
\[
 \phi(\tau,0)=\mu(f),\qquad (D_z^2\phi)(\tau,0)
             =\frac{m\mu(f)}6 E_2(\tau),\qquad m=6\Var(f).
\]
\end{proposition}
\begin{proof}
As a holomorphic modular form of weight zero, $\phi(\tau,0)$
is constant and hence equal to $\mu(f)$. Put $j=C\tau+D$ and
$U(\tau)=(D_z^2\phi)(\tau,0)$. Differentiating \eqref{eq:scalar-law}
twice and comparing with the transformation of
$E_2=1-24\sum_{n\ge1}nq^n/(1-q^n)$ gives
\[
 j^{-2}U(\gamma\tau)=U(\tau)+\frac{mC\mu(f)}{\pi i j},
 \qquad j^{-2}E_2(\gamma\tau)=E_2(\tau)+\frac{6C}{\pi i j}.
\]
Thus $\mathcal A_m(\phi)=m\mu(f)E_2/6-U$ is a holomorphic modular
form of weight two for the full modular group and hence vanishes.
Its constant term gives $m\mu(f)/6=M_2(f)$.
\end{proof}

\begin{theorem}\label{th:weighted-genus}
Let $f$ be weighted homogeneous of degree one with weights $w_i>0$
and an isolated critical point at the origin. Then $J_w$ satisfies
\eqref{eq:scalar-law} with $m=W_f/2$ and
\[
 [q^0]J_w=Z_f(2\pi iz),\qquad
 (D_z^2J_w)(\tau,0)=\frac{\mu(f)W_f}{12}E_2(\tau).
\]
In particular we obtain Hertling's equality~\cite{Her},
$\Var(f)=W_f/12$.
\end{theorem}
\begin{proof}
At $q=0$ the $i$th factor of \eqref{eq:weighted-genus} is
$\sinh((1-w_i)s/2)/\sinh(w_i s/2)$, so \eqref{eq:weighted-character}
gives $[q^0]J_w=Z_f(s)$. The simple zeros at $z=0$ cancel, and
the product expansion of the odd theta function shows that the
Taylor coefficients are holomorphic in $\tau$ and at infinity.
In each quotient the theta multipliers cancel, leaving the
exponential in \eqref{eq:scalar-law} with
\[
 m=\tfrac12\sum_i\big((1-w_i)^2-w_i^2\big)
   =\tfrac12\big(N-2\sum_i w_i\big)=W_f/2.
\]
Proposition~\ref{prop:scalar-obstruction} gives $D_z^2J_w$ at zero
and its constant term $M_2(f)=\mu(f)W_f/12$.
\end{proof}

If $[q^0]\phi=Z_f(2\pi iz)$, then $[q^0]\mathcal A_{W_f/2}(\phi)=\Delta(f)$.
A defect of either sign precludes a scalar genus of this index
under the hypotheses of Proposition~\ref{prop:scalar-obstruction}.

For every member of our family the width prescribes the index
$W_{F_k}/2=10/7$, while the transformation law would require
$m=6\Var(F_k)>10/7$ by \eqref{eq:septicB}. For the septic the
obstruction is the number we found on the transverse Milnor fibre,
\[
 330-\left(330+\frac1{728}\right)
    =\left(\frac17-\frac18\right)
      \left(\frac7{78}-\frac16\right)=-\frac1{728}.
\]

\appendix
\clearpage
\section{Cyclic covers, residues and the Hodge filtration}\label{app:comparison}

At a point the spectral Hirzebruch--Milnor character of Maxim,
Saito and Sch\"urmann~\cite{MSS} assigns the monomial
$y^{p+\theta}$ to Hodge degree $p$ and monodromy phase $\theta$.
In Proposition~\ref{prop:char} we must determine which degrees
occur with each phase. We read $p$ from the filtered logarithmic
complex of the cyclic cover and take $e^{2\pi i\theta}$ to be the
eigenvalue of positive cohomological transport, with $0\leq\theta<1$.

\begin{lemma}\label{lem:deligne}
Let $Y$ be smooth projective, $B$ simple normal crossings, and $U=Y\setminus B$. Let $\mathcal V$ be the rank-one local system associated to a character of a finite cyclic \'etale cover of $U$. Write $L^{\rm ord}$ and $L^c$ for its logarithmic extensions with residues in $[0,1)$ and $(0,1]$, respectively. With the Hodge filtration induced from the cover one has
\[
 \Gr_F^a H^k(U,\mathcal V)
   \simeq H^{k-a}(Y,L^{\rm ord}\otimes\Omega^a_Y(\log B)).
\]
The compactly supported signed Hodge character is
\begin{equation}\label{eq:cpt}
 \sum_{a,k}(-1)^k\dim\Gr_F^a H_c^k(U,\mathcal V)y^a
      =\sum_a(-y)^a\chi(Y,L^c\otimes\Omega_Y^a(\log B)).
\end{equation}
\end{lemma}
\begin{proof}
We shall compactify the cover equivariantly, so that we can
take the summand belonging to our character in the logarithmic
complex itself.

Let $G$ be the cyclic group of the cover and $m=|G|$. Near a
point where the boundary components indexed by $J$ meet, take
$z_j=0$ as their local equations. Extracting a root of a unit
\'etale locally, we can write the equation of the cover over $U$
as $v^m=\prod_{j\in J}z_j^{b_j}$. Normalizing $Y$ in
the cover gives a finite map, toric in the boundary coordinates
and the identity in the others~\cite{Amb}.

On each local sheet the cocharacter lattice is the kernel of
the monodromy map $\Z^J\to G$. Since these lattices restrict to
one another on faces, we may choose a subdivision of the cone
complex of $(Y,B)$ unimodular for these lattices and lift it
to every sheet. The group $G$ permutes the sheets and each
stabilizer acts by translations on the corresponding torus.
Thus the lifted subdivision is $G$-invariant. We obtain a
smooth proper compactification
$\widetilde Y$ with normal crossings boundary $\widetilde B$
\cite[Proposition~2.4 and \S3]{AW}.

Write the map $p$ to the base as
$\widetilde Y\xrightarrow{r}Y'\xrightarrow{\nu}Y$, where $Y'$
is the normalization, $r$ the toroidal resolution and $\nu$ finite.
In the toric coordinates the finite cover enlarges the character
lattice by finite index, and the subdivision leaves the enlarged
lattice unchanged~\cite{Amb}. On tensoring with $\C$ we thus
obtain the same logarithmic one-forms on both sides. The other
coordinates pull back unchanged, so by taking exterior powers
we can identify $p^*\Omega_Y^a(\log B)$ with
$\Omega_{\widetilde Y}^a(\log\widetilde B)$.

Since the toric singularities in these charts are rational,
$Rr_*\mathcal O_{\widetilde Y}=\mathcal O_{Y'}$, and since
$\nu$ is finite it has no higher direct images on coherent
sheaves. The projection formula gives
\[
 Rp_*\Omega_{\widetilde Y}^a(\log\widetilde B)
      \simeq\Omega_Y^a(\log B)\otimes p_*\mathcal O_{\widetilde Y}.
\]
See also~\cite[3.21--3.22]{EV} for this direct image on a
normal crossings pair. The ordinary logarithmic extensions are
precisely the character summands of
$p_*\mathcal O_{\widetilde Y}$~\cite[Theorem~3.2(a) and Corollary~3.11]{EV}.
Indeed, in our chart the summand of character
$\ell$ has local generator $v^\ell\prod z_j^{-\floor{\ell b_j/m}}$.
Its residue is $\{\ell b_j/m\}$ along $z_j=0$ and hence is zero
wherever the local monodromy is trivial.

Deligne's logarithmic Hodge spectral sequence for the smooth
compactification of the cover degenerates at
$E_1$~\cite[Corollary~3.2.13(ii)]{Del}. Since the deck group
preserves the filtration by form degree, the projector over $\C$
onto our character splits both the filtered complex and its
spectral sequence. In form degree $a$ the direct image just
computed gives on $Y$ the eigensheaf
$L^{\rm ord}\otimes\Omega_Y^a(\log B)$. Its cohomology in degree $k-a$ is therefore
$\mathrm{Gr}_F^aH^k(U,\mathcal V)$. This proves the first assertion,
the finite monodromy case of the degeneration theorem for unitary
coefficients~\cite{Tim}.

For compact supports it matters which endpoint of the residue
interval we include. Put $e=\dim Y$ and let $M$ be the ordinary
extension of $\mathcal V^\vee$. Dualizing $M$ changes $\rho_j(M)$
to $-\rho_j(M)$, and twisting the dual by $\mathcal O(-B)$ adds
one to each residue. The residues $1-\rho_j(M)$ thus lie in
$(0,1]$ and take the value $1$ precisely where $M$ has residue
zero. This gives the extension $L^c$.

To see how the twist enters the calculation, write $h_c$ and $h$ for the signed
Hodge characters of compactly supported and ordinary cohomology.
Poincar\'e duality on the cover pairs inverse characters and gives
$h_c(U,\mathcal V;y)=y^e h(U,\mathcal V^\vee;y^{-1})$.
On the logarithmic forms, the twist by the negative of the
boundary comes from $\det\Omega_Y^1(\log B)=K_Y(B)$, for by
Serre duality
\[
 \chi(Y,M\otimes\Omega_Y^a(\log B))
 =(-1)^e\chi(Y,L^c\otimes\Omega_Y^{e-a}(\log B)).
\]
Substituting in the ordinary character of the dual local system
and replacing the index by its complement gives \eqref{eq:cpt}.
\end{proof}

\subsection*{The deck action}
To settle the sign of the residue we follow the roots round
two loops.
Locally $f\circ\pi=u w^m$, where $m=m_I$ and
$w=\prod_{i\in I}z_i^{m_i/m}$. Denef and Loeser take the cover
$v^m=u^{-1}$ with geometric generator
$\gamma(v)=e^{2\pi i/m}v$~\cite[\S3.3]{DL}.

Fix a point of the stratum and turn the Milnor parameter $t$
once round zero in the positive direction. The roots of $w^m=t/u$
are permuted by $\gamma$. Since transporting a cycle and a
cohomology class together preserves their pairing, transport
on cohomology is pullback by the inverse,
$T=(\gamma^{-1})^*$~\cite[(2.1.2)]{DSLimit}.

Now go round a boundary component of multiplicity $b$. In a
transverse coordinate $z$ write $u=z^b u_0$ with $u_0$ a unit.
A positive turn of $z$ permutes the roots of $v^m=u^{-1}$
by $\gamma^{-b}$, so inverse pullback gives $(\gamma^b)^*=T^{-b}$.
On the $e^{2\pi i\theta}$-eigenspace this is the monodromy of
$u^*K_{-\theta}$ in Proposition~\ref{prop:char}. Comparing with
the horizontal monodromy of $d+\rho\,dz/z$, namely $e^{-2\pi i\rho}$,
determines the residue modulo integers. For compact supports
$\rho=1$ when $b\theta$ is integral.

With this convention the shifted spectral multiplicity is
\[
 n_\alpha=\dim\Gr_F^{\floor{N-\alpha}}
      \widetilde H^{N-1}(F_f,\C)_{\exp(-2\pi i\alpha)} .
\]
Thus the Hodge index $a$ and the eigenphase $\theta\in[0,1)$
give the decomposition $a+\theta$ of $N-\alpha$ into integral
and fractional parts, even for integral spectral numbers, when
$\theta=0$. The reflection formula and spectral
symmetry~\cite[(2.4.4)--(2.4.6)]{DSLimit} give the unreflected
expression of Proposition~\ref{prop:char}.

\subsection*{An ordinary triple point}

In this example, inverting the deck action preserves the multiset
of eigenvalues but changes the pairing of phases and Hodge degrees.

One blowup resolves $x^3+y^3=0$, giving the exceptional curve
$\PP^1$ with three boundary points. For the phases $0,1/3,2/3$
the extensions for compact supports have degrees $-3,-1,-2$,
respectively. Since $\deg\Omega^1(\log B)=1$, Riemann--Roch
on the curve gives the three signed characters $-2+y,-y,-1$.
We multiply each by its phase factor $y^\theta$ and add
$3(1-y)$ for the three crossing points. The unreduced character is
\[
 (-2+y)-y^{4/3}-y^{2/3}+3(1-y)
       =1-y^{2/3}-2y-y^{4/3}.
\]
After subtracting the constant and applying the cohomological
sign we obtain the shifted spectrum $y^{2/3}+2y+y^{4/3}$.
Inverting the deck action alone would exchange the last two
characters and give $y^{1/3}+2y+y^{5/3}$. The weighted homogeneous
formula gives $(y^{1/3}+y^{2/3})^2$, confirming the first choice
of action and fractional Hodge shift.

\section{Lattice sums and interpolation}\label{app:cert}

Write $q=7+k$ as in Section~\ref{sec:septic-cones}. To prove
\eqref{eq:absolute} we express the two moments as finite sums
and show why nine pairs of axial degrees suffice.

\subsection*{Lattice points in half-open boxes}
Fix $J$ with $j=|J|$. To restrict the closed cones of
\eqref{eq:seven} to $O_J$ we discard the generators
outside this orthant, since all their coordinates are nonnegative.
Let $\mathcal M_J$ be the set of distinct maximal cones so obtained.
An intersection of such cones is generated by their common rays.
By inclusion--exclusion we count the lattice points of $\sigma$
with coefficient
\[
 n_{J,\sigma}=\sum_{\substack{\varnothing\ne T\subseteq\mathcal M_J\\
                        \bigcap_{\tau\in T}\tau=\sigma}}(-1)^{|T|+1}.
\]
For each cone $\sigma$ of rank $r$ we need only three sums
over the lattice points of its half-open box,
\[
 h=\#(\Pi\cap\Z^4),\qquad b=\sum_{\Pi\cap\Z^4}\nu,\qquad
 c=\sum_{\Pi\cap\Z^4}\nu^2 .
\]
At $t=1$ the cone contributes $(-1)^j n_{J,\sigma}h$ to $\mu$ if
$j=r$, and zero otherwise. For $M_2$ we put $t=e^s$ and centre the
exponents at two, so that the contribution is $(-1)^j n_{J,\sigma}$
times the second derivative at $s=0$ of
$(1-e^s)^{j-r}\sum_{p\in\Pi\cap\Z^4}e^{(\nu(p)-2)s}$.
According to the order of vanishing of the first factor, the
second derivative is
\[
 \begin{cases}
 c-4b+4h,&j=r,\\
 3h-2b,&j=r+1,\\
 2h,&j=r+2,\\
 0,&j>r+2 .
 \end{cases}
\]
For the full list of spectral multiplicities one can instead
expand $(1-t)^{j-r}$ by the binomial theorem.

To enumerate the box, form the $4\times r$ matrix $V$ of
generators of $\sigma$ and choose a nonsingular $r\times r$
submatrix $A$ by selecting rows of $V$. The columns of $A^{-1}$
generate the finite group $A^{-1}\Z^r/\Z^r$. Take the unique
representative $s\in[0,1)^r$ of each class. Since $As$ is
integral, we need test only the other coordinates of $Vs$ for
integrality. For the representatives passing this test, $Vs$
runs once through the lattice points of $\Pi$, with weight
$\nu(Vs)=\sum_i s_i$. In particular we count in the saturated
lattice even for a cone of lower dimension. The cone of rank
zero contributes only the origin, of weight zero.

\subsection*{Interpolation in the two degrees}
Suppose the cone contains the axial generator $P$. On projecting
along its axis we obtain independent vectors from the other
generators, since any dependence would lift to a relation between
them and $P$. Integrality in the projected lattice therefore
selects a finite set of coefficient vectors independent of $q$.
For each such vector the coefficient of $P$ is $(l+\beta)/q$
with $\beta$ fixed. Summing its powers of orders $0,1,2$ over
$0\leq l<q$ gives, respectively,
\[
 q,\qquad (q-1)/2+\beta,\qquad q/3+\beta-1/2+B_2(\beta)/q .
\]
The same argument applies to $Q$ and $M$. When both axes occur,
project along both. Once the coefficients of the other generators
have been fixed, each omitted coordinate equation involves just
one axial variable, and hence the double sum factors even for the
mixed monomial. Since the incidence coefficients of the subdivision
are constant throughout $q\geq8,M\geq9$, both $\mu$ and $\mu\Var$
lie in the span of $q^i M^j$ with $-1\leq i,j\leq1$.

Three values of each degree now suffice. For each $q$ in the
table the three choices $M=10,11,12$ give the same row.
At all nine pairs the other triangulation of the circuit,
$ACDE,ABDE,ABCD$, gives the same spectral polynomial, coefficient
by coefficient.
\begin{center}
\begin{tabular}{rrrr}
\toprule
$q$&$\mu$&$\mu\Var$&$\mu W/12-\mu\Var$\\
\midrule
8&1386&$240241/728$&$-1/728$\\
9&1476&$287822/819$&$-2/819$\\
10&1566&$339303/910$&$-3/910$\\
\bottomrule
\end{tabular}
\end{center}
Subtracting from each moment its proposed value in
\eqref{eq:absolute} and multiplying by $qM$ gives a polynomial
of degree at most two in each variable. For each of the three
values of $M$ the polynomial vanishes at three values of $q$
and hence identically in $q$. Interpolating in $M$ proves the
formulas for the zeroth and second moments throughout $q\geq8$,
$M\geq9$.

\section{Toric intersection numbers}\label{app:direct}

We give the subdivision used in Proposition~\ref{prop:direct}
and compute its intersection numbers by divisor relations and
by fixed-point localization. Decomposing the strata into toric
orbits then allows us to collect the same terms by Newton face
and to compare the divisor of multiplicity $728$ with the fibre
over $p$.

\subsection*{The regular subdivision}
Starting with the six exponents of \eqref{eq:sequel-septic},
we want to fix on each cone both a minimizing monomial and a
least coordinate of the valuation vector $v$. For each
$a\in\mathcal A$ and each $j$ take the full-dimensional cones
defined by
\[
 v_j\geq0,\qquad v_i-v_j\geq0\ (i\ne j),\qquad
                  \langle b-a,v\rangle\geq0\ (b\in\mathcal A).
\]
Here $v_i$ denotes a coordinate of the valuation vector. With
their faces these cones give the common refinement of the normal
fan of the six monomials and the fan of the ordinary blowup.
For each independent triple of active walls the common kernel
in $\mathbb Z^4$ has two primitive generators. Those satisfying
all the inequalities of the cone give its extreme rays.

Intersect the cones with $\sum v_i=1$ and order the vertices of
each section lexicographically by their \emph{primitive} ray
vectors. The pulling triangulation joins the first vertex to the
facets which omit it, triangulating these recursively in the same
way. Since the order restricts to every face, the triangulations
agree on common faces. We now have $23$ maximal cones.

To specify the smooth refinement uniquely, write each simplicial
cone as the lexicographically ordered tuple of its primitive
generators. Choose a cone of largest absolute determinant $D>1$,
taking the first in lexicographic order in case of a tie.
For its generators $v_1,\ldots,v_4$ the nonzero tuples
$c\in\{0,\ldots,D-1\}^4$ for which $\sum c_iv_i/D$ is integral
give all the nonzero lattice points of the fundamental
parallelepiped. As in the box calculation, the columns of the
inverse matrix generate the finite quotient.

Choose the tuple minimizing $(\sum c_i,\max c_i,c)$ lexicographically
and take the primitive vector on the ray through $\sum c_iv_i/D$.
Make the star subdivision at this ray in every cone containing
the smallest face in which the ray lies. In that face the positive
coefficients of the new vector are all strictly less than one,
and passing to the primitive vector can only decrease them.
Each new absolute determinant is the old one multiplied by one of
these coefficients. The ordered multiset of absolute determinants
therefore decreases, so the procedure terminates. Here it takes
$184$ star subdivisions. The Newton and blowup fans are coherent,
the pulling triangulation is a coherent refinement, and star
subdivisions are projective toric modifications.

In the resulting fan all $658$ determinants have absolute value
one. Each interior face of dimension three occurs twice and each
exterior one once. The sections of the $658$ maximal cones by
$\sum_i v_i=1$ have total normalized volume
$\sum_\sigma 1/\prod_{v\in\sigma}(\sum_j v_j)=1$.
On each cone there is a common minimizing monomial and a common
least coordinate. Every new ray has positive multiplicity.

To check nondegeneracy over the origin it suffices to examine
rays with all coordinates positive. Indeed, the cone of any
orbit over the origin contains such a ray, and every monomial
minimizing on the cone also minimizes at the ray. At each of
these rays either the minimizing exponent columns are independent
or the minimizers are the five septic monomials. In the latter
case every four columns are independent, and for the circuit
itself the unique relation excludes a torus critical point by
Section~\ref{sec:septic-cones}.

\subsection*{Products of four divisors}
Consider a product of four divisors, at least one of them compact
and invariant. Substitute $S=-\sum_v m(v)D_v$ wherever the strict
transform occurs. A product of invariant divisors vanishes unless
their rays lie in a common cone. For four distinct rays of a
maximal cone the degree is one, since the divisors meet
transversely at its fixed point.

If a factor occurs more than once, write the product as $D_v M$
with $v$ a repeated ray, and let $\tau$ be the set of distinct
rays in the product. Extend $\tau$ to a smooth maximal cone.
For the element $u$ of the dual basis with $\langle u,v\rangle=1$
we have $\langle u,h\rangle=0$ on $\tau\setminus\{v\}$. Intersecting
the divisor of the corresponding character with $M$ gives
\begin{equation}\label{eq:recurrence}
 \int D_v M=-\sum_{\substack{h\notin\tau\\\tau\cup\{h\}\text{ in a cone}}}
                   \langle u,h\rangle\int D_h M .
\end{equation}
Each summand involves one more distinct ray, so the recursion
ends with transverse intersections. Even if $v$ is the only
compact ray in the support of $D_vM$, the factor $D_v$ occurs
in $M$. We can thus take degrees on a compact divisor at every
step, although the toric fourfold is noncomplete. The divisor
relation makes the result independent of the extending cone.

To apply the recursion to the Chern classes, put $Z=\{v:m(v)=0\}$.
The degree-$h$ part of \eqref{eq:toricdata} is
\[
 C_h=\sum_{\substack{J\subseteq Z\\|J|\leq h}}(-S)^{h-|J|}\prod_{v\in J}D_v .
\]
For the terms of \eqref{eq:G} we multiply $C_e$, $C_1C_{e-1}$,
$D_j C_{e-1}$ and $D_jD_h C_{e-2}$ by $[E_I]$ and apply
\eqref{eq:recurrence}.

The possible $I$ come from faces spanned by rays of positive
multiplicity and containing at least one compact ray. Take the
rays of each such face with and without $S$, subject to $|I|\leq3$.
For $|I|=1,2,3$ this gives $169$, $767$ and $1312$ candidates,
respectively. Empty intersections contribute zero. Counting each
symmetric pair $Q_{Ijh}=Q_{Ihj}$ once gives $2733$ nonzero degrees.

\subsection*{Residue sums and localization}
We can use the same degrees for every character. Put $m=m_I$,
$\theta=k/m$ and write $z_j(k)=m-2r_j(k)$, where $r_j(k)$ represents
$km_j\bmod m$ in $\{1,\ldots,m\}$. Compact supports require the
upper endpoint for the zero class. The character-dependent terms are
\[
 U_{I,\theta}=\frac1{2m}\sum_j z_j(k)L_{Ij},\qquad
 V_{I,\theta}=\frac1{4m^2}\sum_{j,h}z_j(k)z_h(k)Q_{Ijh}
                       -\frac1{12}\sum_jQ_{Ijj}.
\]
In the sum over ordered pairs each mixed term occurs twice.
Substitution in \eqref{eq:G}, with $a_\theta=k/m-1/2$, gives
the following totals for Proposition~\ref{prop:direct}. In the
first column of sums $S$ can occur only in the boundary.
\begin{center}
\begin{tabular}{clrr}
\toprule
$|I|$&term summed&invariant $I$&$S\in I$\\
\midrule
1&$A_I/(6m_I)$&$-4895/2184$&---\\
1&$m_IT_I/6$&$-649/6$&---\\
1&$\sum_\theta V_{I,\theta}$&$6613/6$&---\\
1&$-2\sum_\theta a_\theta U_{I,\theta}$&$22187/182$&---\\
2&$2\sum_\theta U_{I,\theta}$&$-3324$&$-52$\\
2&$-2\sum_\theta a_\theta A_I$&$36$&$98$\\
3&$2m_I A_I$&$2210$&$54$\\
\bottomrule
\end{tabular}
\end{center}

The diagonal terms of $V$ and the linear terms at double crossings
can be summed directly. Put $d_j=\gcd(m,m_j)$. As $k$ runs from
$0$ to $m-1$, each multiple of $d_j$ in $\{1,\ldots,m\}$ occurs
$d_j$ times among the $r_j(k)$, whence
\[
 \sum_{k=0}^{m-1} B_2\bigl(r_j(k)/m\bigr)=\frac{d_j^2}{6m},
 \qquad
 \sum_{k=0}^{m-1}\frac{z_j(k)}{m}=-d_j .
\]

For a second calculation of the degrees we use fixed-point
localization~\cite{EG}. In the chart of a maximal cone $\sigma$
write $w_v$ for the coordinate of $\xi=(2,11,101,1009)$ along
the corresponding generator in the ray basis. These coordinates
are nonzero in every chart used. Choose an equivariant lift of
$D_v$ whose restriction to the fixed point is $w_v$ for $v\in\sigma$
and zero otherwise. For $S$ we use the linear substitution in
\eqref{eq:toricdata}. Since only its divisor class enters, the
strict transform itself need not carry a torus action.

Evaluate the product of degree four at each fixed point, divide
by $\prod_{v\in\sigma}w_v$ and sum. Since the product has a
compact invariant factor, the normal weight of the corresponding
divisor cancels its factor in the denominator. We have thus
applied localization on the compact divisor. The answers agree
entry by entry with the integer degrees in \eqref{eq:integerdegrees}
and with the values of $A_I$ and $T_I$.

For $A_I=\chi_c(E_I^\circ)$ the Newton faces give a third
calculation. Let $O$ be an orbit over the origin of dimension
$h>0$ and translate the convex hull $P_O$ of the minimizing
exponents into the character lattice of $O$. By nondegeneracy
the torus hypersurface formula~\cite[Remark~4.5]{DK} gives
$\chi_c(S\cap O)=(-1)^{h-1}\operatorname{Vol}_{\Z}(P_O)$,
with volume normalized in dimension $h$. If $P_O$ has smaller
dimension, a positive-dimensional torus factor makes the Euler
characteristic zero. At a fixed point the face polynomial is a
monomial, so $S$ misses the point.

Index each orbit $O$ by the rays of positive multiplicity in
its cone. The complement of $S\cap O$ in the orbit contributes
its Euler characteristic to the stratum with this index set,
and the intersection itself to the stratum obtained by adjoining
$S$ to the set. Summing over the orbits gives all $2248$ values
of $A_I$ without using logarithmic Chern classes.

The linear term of \eqref{eq:resolution} supplies a check on the
degrees, for spectral symmetry gives $Z_f'(0)=0$ and hence
\[
  \sum_{|I|=1}\sum_\theta(a_\theta A_I-U_{I,\theta})
       -\sum_{|I|=2}m_I A_I+N/2=0.
\]
The three terms are indeed $243,-245,2$.

\subsection*{Subdivision and the Newton faces}\label{app:orbit-cancellation}

To pass from the strata of Proposition~\ref{prop:direct} to
the faces of Section~\ref{sec:local-cancellation}, we first
separate the orbits over the singular point. In the chart of
$p$ the change of coordinates on the fan is
\[
           v\longmapsto(v_1-v_4,v_2-v_4,v_3-v_4,v_4).
\]
This change is unimodular and replaces the last coordinate
on the exponent lattice by the total degree. The cones of
the chart therefore subdivide the normal fan of $t^7(h+t)$.
Of the $2923$ toric orbits over the origin, $1695$
lie over $p$.

We shall see how the terms introduced by this subdivision cancel
in Saito's descent theorem~\cite[Theorem~A.2 and Proposition~A.2]{SaiDescent}.
Fix a compact face $\sigma$ and its normal cone $\kappa$ of
dimension $c=4-\dim\sigma$. For each cone $\gamma$ of the subdivision
whose relative interior lies in that of $\kappa$, put $l=\dim\gamma$
and let $J$ be the set of its rays of multiplicity zero. These
are coordinate rays. Thus $l-|J|$ components of positive
multiplicity meet along the orbit before we adjoin $S$.

The face polynomial $f_\sigma$ gives two characters, one for
the complement of the strict transform and one for the strict
transform itself. Let $W_\sigma$ be the character of the hypersurface
$f_\sigma=1$ in the torus with character lattice
$\Z^4\cap\operatorname{span}_{\mathbb R}\sigma$. A linear form $\nu$
taking the value one on $\sigma$ gives the geometric action
$x^b\mapsto e(\nu(b))x^b$. As in Proposition~\ref{prop:char},
cohomological transport uses inverse pullback. Let $V_\sigma$
be the character of $f_\sigma/x^{a_0}=0$ in the torus of the
saturated difference lattice, where $a_0$ is any vertex. Both
characters use compact supports. Put
\[
             R_\sigma=W_\sigma+(1-y)V_\sigma .
\]
The two parts of the orbit, outside and inside $S$, together
contribute
\begin{equation}\label{eq:local-orbit}
 (1-y)^{l-|J|-1}(y-1)^{c-l}R_\sigma
     =(-1)^{c-l}(1-y)^{c-|J|-1}R_\sigma .
\end{equation}

In a unimodular chart every exponent on the face has
the same first $l$ entries, namely the vector of multiplicities.
Dividing by their gcd gives a primitive vector which, with the
other coordinate directions, spans a saturated lattice of rank
$5-l$. In these coordinates the cyclic cover of the complement
has equation $z^{m} f_{\rm orb}=1$, where $m$ is the gcd and
$f_{\rm orb}$ is the face polynomial with the exceptional monomial
removed. Splitting off the saturated span of the exponents gives
the hypersurface defining $W_\sigma$ times a torus of dimension
$c-l$. The action $z\mapsto e(1/m)z$ induces the stated
action on the hypersurface, since the face exponents have
$z$-coordinate $m$. On the extra torus the deck group acts by translations
and hence trivially on cohomology. On $S$ the covering degree is
one. Dividing by a monomial and taking differences of exponents
gives $V_\sigma$ with the same torus factor. This proves
\eqref{eq:local-orbit}.

We sum the signs for each fixed set of zero rays.
The coordinate rays missing from the support of $\sigma$
span a face $\tau$ of $\kappa$ on which the multiplicity is
zero. This face is unsubdivided.
For each face $\eta$ of $\tau$ the sum of $(-1)^{c-l}$ over
the above cones $\gamma$ containing $\eta$ is one. Their
images modulo the span of $\eta$ partition the relative interior
of the quotient cone into relatively open cones, and a relatively
open cone of dimension $b$ has compactly supported Euler
characteristic $(-1)^b$. By inclusion--exclusion the sum for a
prescribed \emph{exact} set $J$ is zero unless $J$ consists of all
the rays of $\tau$, when it is one. For a simplex the contribution
is therefore $(1-y)^{s_\sigma-r_\sigma} R_\sigma$.

To prove $R_\sigma=(-1)^{r_\sigma-1}B_\sigma$, apply Saito's
motivic formula and \eqref{eq:face-descent} to the face polynomial
alone. Its compact faces are $\sigma$ and its nonempty proper
faces. By induction on dimension the proper faces have the same
contributions in the two formulas. Subtracting them and cancelling
the common power of $1-y$ gives the identity.

Consider the vertex $P$ over $p$, for which $c=4$ and
$R_P=B_P=\sum_{j=0}^7y^{j/8}$. When $J$ consists of the
$z$-ray alone there are $104,168,64$ cones with $c-l=0,1,2$,
respectively. Their contribution to $G_p(8)$ is
\[
             (104-168+64)\,\mathcal D\big((1-y)^2 B_P\big)
                         =(104-168+64)\,16=0 .
\]
Only the full set of three zero rays contributes. The large
numbers in Section~\ref{sec:direct} arise when we add
the same terms according to the number of positive components,
as in the table below for the three unpaired faces.

To compute the entries by logarithmic intersections, cut the
invariant stratum by the zero rays in $J$ and add the other zero
rays to its boundary. For the full toric boundary with $S$ we
have $C=1/(1+S)$. Give the new boundary components residue one.
The cut lowers the dimension of the stratum, but the crossing factor
is unchanged. Thus in the proof of Theorem~\ref{th:global} we
replace $e_I$ by $e_I-|J|$ and $a_\theta$ by $a_\theta-|J|/2$.
We still subtract one third of the value at zero from the second
derivative.
\[
\begin{array}{lrrrr}
\toprule
 \sigma & |I|=1 & |I|=2 & |I|=3 & \text{sum}\\
\midrule
 P    &45241/48&-3389&2464&841/48\\
 CDE  &0&5&-2&3\\
 CDEP &191783/4368&5&0&213623/4368\\
\bottomrule
\end{array}
\]
The boxes alone give the last column. By the weighted homogeneous
formula of Section~\ref{sec:weighted-equality} the transverse
spectral numbers are
\[
 a=(25i+16j+11l)/91,\qquad
 1\le i\le3,\quad 1\le j\le5,\quad 1\le l\le6 .
\]
Those with $7a$ integral are the fractions with numerators
$4,8,9,12,13,17$ and denominator seven. Together with zero
they give the weights of $B_{CDE}$, whence
$\mathcal D((1-y)B_{CDE})=3$. To evaluate the constant in
\eqref{eq:local-G}, put $b_r=\sum_{\{7a\}=r/13}(2a-3)$.
The indicated ranges give
\[
 13(b_1,\ldots,b_6)=(15,17,-7,21,-3,-1),\qquad
 b_0=0,\quad b_{13-r}=-b_r\quad(1\leq r\leq6).
\]
Thus $\sum_{r=0}^{12}(1/2-r/13)b_r=28/13$.

\subsection*{The fibre and the divisor of multiplicity 728}

A stratum of the total transform can meet the fibre over the
singular point without lying in it. Let $V_I$ be
the intersection of the invariant divisors indexed by $I$, omitting
$S$ if it occurs. The image of $V_I$ on the first blowup is $p$
precisely when the fourth coordinate of $\sum_{v\in I,\ v\ne S}v$
is strictly smaller than the other three. Grouping the terms of
\eqref{eq:G} by this test gives
\[
\begin{array}{lrrr}
\toprule
 & |I|=1 & |I|=2 & |I|=3\\
\midrule
 V_I\text{ maps to }p & 4677719/4368 & -3035 & 2034\\
 \text{Otherwise} & 4789/112 & -207 & 230\\
\bottomrule
\end{array}
\]
To compute the contribution of the fibre we must apply the
test to each orbit, including its zero rays. Twenty orbits in
the second row lie over $p$, all with lowest monomial $w^8$.

Write $v_i=(2i,i+1,i,i)$, $1\leq i\leq5$. In the following list
of the twenty orbits each entry in the second column specifies
a set of coordinate rays to adjoin to those in the first.
\[
\begin{array}{ll}
\toprule
 \text{positive rays}&\text{zero rays}\\
\midrule
 v_1 & z,\ xz,\ yz,\ xyz\\
 v_i\ (2\leq i\leq5)&z,\ xz\\
 v_{i-1},v_i\ (2\leq i\leq5)&z,\ xz\\
\bottomrule
\end{array}
\]
In \eqref{eq:local-orbit} the last two lines cancel for each
$i$, and the first gives $((y-1)^2+2(y-1)+1)B_P=y^2B_P$.
The sum over strata mapping to the point must therefore be
corrected by
$\mathcal D(y^2B_P)=-23/48$. This gives $G_p(8)=50543/728$ as in Section~\ref{sec:direct}.
In the second row we make the opposite correction and subtract
$\mathcal D(1)=11/3$ for the constants, giving
\[
           \frac{4789}{112}-207+230+\frac{23}{48}-\frac{11}{3}=\frac{438}7 .
\]

Finally compare the facet $CDEP$ with its divisor $D_v$, where
$v=(116,107,102,91)$. For the single-component term of $D_v$
we need the cones whose only positive ray is $v$. Their sets of
zero rays are $\varnothing,x,y,z,xz,yz$, with respective faces
$CDEP,DP,CP,EP,P,P$. We take only the part outside $S$.

The cone on $CDEP$ has determinant $728$ and the facet has lattice
distance $728$, so its normalized volume is one. Hence $V_{CDEP}$
is the character of a projective plane with four lines in general
position removed, namely $y^2-3y+3$. For each of the three edges the
corresponding hypersurface is a point and the box is $B_P$. Putting
$a=y-1$, we obtain for the single component the character
\[
 \begin{aligned}
  &-B_{CDEP}+a(y^2-3y+3)+3a(-B_P+a)+2aB_P\\
  &\hspace{25mm}=-B_{CDEP}+(y-1)(y^2-B_P).
 \end{aligned}
\]
The second term on the right contributes $18$, the difference
between $213623/4368$ from the facet and $292247/4368$ from
the divisor.

Subtract this character and the correction $y^2B_P$ from
\eqref{eq:three-faces}. We obtain the character of the other
terms in the first row of the table at the beginning of this
subsection, including all orders of crossing,
\[
                  (1-y)(B_{CDE}+yB_P+y^2).
\]
The three summands contribute $3,1,-1$ respectively, which
explains the cancellation
\[
 \left(\frac{4677719}{4368}-\frac{292247}{4368}\right)-3035+2034
          =1004-3035+2034=3 .
\]
In particular $G_\pi(F)-292247/4368=21871/336$, whose denominator
is prime to thirteen. The contribution of an individual divisor
refers to the chosen resolution. The sum over $p$, given by
\eqref{eq:local-character}, is independent of the subdivision.

\section*{Acknowledgements}
We thank Morihiko Saito for sharing his computation of the spectrum
of the septic.

Enrique Becerra thanks the Institute for the Mathematical Sciences of the Americas (IMSA) at the University of Miami for its hospitality during part of this work. Ludmil Katzarkov acknowledges support from the Simons Foundation (grant SFI-MPS-T-Institutes-00007697 and Simons Investigators Award 003136), the Ministry of Education and Science of the Republic of Bulgaria (grant DO1-239/10.12.2024), and the National Science Foundation (FRG grants DMS-2245099 and DMS-2255039). Ernesto Lupercio acknowledges support from the Simons Foundation (grant SFI-MPS-T-Institutes-00007697) and the Ministry of Education and Science of the Republic of Bulgaria (grant DO1-239/10.12.2024). He thanks Cinvestav for sabbatical leave, IMSA for hospitality and support, and Mikhail Shkolnikov for helpful conversations.

\noindent\textit{Use of artificial intelligence.}
Under the authors' direction, OpenAI Codex (GPT-6) wrote code for
the search for the septic and for the verification of the Newton,
intersection and modular calculations. Anthropic Claude (Fable 5.2)
reviewed the counterexample, supplied two additional toric resolutions,
checked the action conventions. ChatGPT
(GPT-6.2) assisted with reviewing the exposition and checks
of the arguments. Codex assisted in testing the strengthened
surface bound. The authors take full responsibility for the
final content.

\raggedbottom


\begin{thebibliography}{99}
\bibitem{AW} D. Abramovich and J. Wang, Equivariant resolution of singularities in characteristic~$0$, \emph{Math. Res. Lett.} \textbf{4} (1997), 427--433. \href{https://arxiv.org/abs/alg-geom/9609013}{arXiv:alg-geom/9609013}.
\bibitem{AC} N. A'Campo, La fonction z\^eta d'une monodromie, \emph{Comment. Math. Helv.} \textbf{50} (1975), 233--248.
\bibitem{AYS} O. Aharony, S. Yankielowicz and A. N. Schellekens, Charge sum rules in $N=2$ theories, \emph{Nuclear Phys. B} \textbf{418} (1994), 157--172. \href{https://doi.org/10.1016/0550-3213(94)90242-9}{doi:10.1016/0550-3213(94)90242-9}.
\bibitem{AS} P. Almir\'on and M. Schulze, Limit spectral distribution for non-degenerate hypersurface singularities, \emph{C. R. Math.} \textbf{360} (2022), 699--710.
\bibitem{Amb} F. Ambro, Cyclic covers and toroidal embeddings, \emph{Eur. J. Math.} \textbf{2} (2016), 9--44.
\bibitem{ALM} E. Artal Bartolo, I. Luengo and A. Melle Hern\'andez, Superisolated surface singularities, in \emph{Singularities and Computer Algebra}, London Math. Soc. Lecture Note Ser. \textbf{324}, Cambridge Univ. Press, 2006, 13--40.
\bibitem{BKL} E. Becerra, L. Katzarkov and E. Lupercio, A counterexample to Hertling's variance conjecture, \href{https://arxiv.org/abs/2612.09166}{arXiv:2612.09166} [math.AG] (2026), 3 pp.
\bibitem{Bre} T. Br\'elivet, The Hertling conjecture in dimension 2, \href{https://arxiv.org/abs/math/0405489}{arXiv:math/0405489} (2004).
\bibitem{BH} T. Br\'elivet and C. Hertling, Bernoulli moments of spectral numbers and Hodge numbers, \emph{J. Singul.} \textbf{20} (2020), 205--231.
\bibitem{Bud} N. Budur, On Hodge spectrum and multiplier ideals, \emph{Math. Ann.} \textbf{327} (2003), 257--270.
\bibitem{DK} V. I. Danilov and A. G. Khovanskii, Newton polyhedra and an algorithm for computing Hodge--Deligne numbers, \emph{Math. USSR-Izv.} \textbf{29} (1987), 279--298.
\bibitem{Del} P. Deligne, Th\'eorie de Hodge II, \emph{Publ. Math. IH\'ES} \textbf{40} (1971), 5--57.
\bibitem{DL} J. Denef and F. Loeser, Geometry on arc spaces of algebraic varieties, in \emph{European Congress of Mathematics}, Vol. I, Progr. Math. \textbf{201}, Birkh\"auser, 2001, 327--348. \href{https://arxiv.org/abs/math/0006050}{arXiv:math/0006050}.
\bibitem{DLIgusa} J. Denef and F. Loeser, Motivic Igusa zeta functions, \emph{J. Algebraic Geom.} \textbf{7} (1998), 505--537. \href{https://arxiv.org/abs/math/9803040}{arXiv:math/9803040}.
\bibitem{DLTS} J. Denef and F. Loeser, Motivic exponential integrals and a motivic Thom--Sebastiani theorem, \emph{Duke Math. J.} \textbf{99} (1999), 285--309.
\bibitem{DS} A. Dimca and M. Saito, Number of Jordan blocks of the maximal size for local monodromies, \emph{Compos. Math.} \textbf{150} (2014), 344--368.
\bibitem{DSLimit} A. Dimca and M. Saito, Some remarks on limit mixed Hodge structures and spectrum, \emph{An. \c Stiin\c t. Univ. Ovidius Constan\c ta Ser. Mat.} \textbf{22} (2014), no.~2, 69--78.
\bibitem{Dou} A. Douai, Global spectra, polytopes and stacky invariants, \href{https://arxiv.org/abs/1603.08693}{arXiv:1603.08693}.
\bibitem{ET} W. Ebeling and A. Takahashi, Variance of the exponents of orbifold Landau--Ginzburg models, \emph{Math. Res. Lett.} \textbf{20} (2013), 51--65.
\bibitem{EG} D. Edidin and W. Graham, Localization in equivariant intersection theory and the Bott residue formula, \emph{Amer. J. Math.} \textbf{120} (1998), 619--636.
\bibitem{EF} D. Eriksson and G. Freixas i Montplet, Spectrum of singularities, analytic torsion and Calabi--Yau degenerations, \href{https://arxiv.org/abs/2609.12849}{arXiv:2609.12849} (2026).
\bibitem{EV} H. Esnault and E. Viehweg, \emph{Lectures on Vanishing Theorems}, DMV Seminar \textbf{20}, Birkh\"auser, Basel, 1992.
\bibitem{Fulton} W. Fulton, \emph{Introduction to Toric Varieties}, Annals of Mathematics Studies \textbf{131}, Princeton Univ. Press, 1993.
\bibitem{Gri} V. Gritsenko, Elliptic genus of Calabi--Yau manifolds and Jacobi and Siegel modular forms, \href{https://arxiv.org/abs/math/9906190}{arXiv:math/9906190} (1999).
\bibitem{Her} C. Hertling, Frobenius manifolds and variance of the spectral numbers, in \emph{New Developments in Singularity Theory}, Kluwer, 2001, 235--255.
\bibitem{JKSY} S.-J. Jung, I.-K. Kim, M. Saito and Y. Yoon, Some remarks on the generalized Hertling conjecture for Tjurina spectrum, \href{https://arxiv.org/abs/2406.06242v9}{arXiv:2406.06242v9} (2026).
\bibitem{KYY} T. Kawai, Y. Yamada and S.-K. Yang, Elliptic genera and $N=2$ superconformal field theory, \emph{Nuclear Phys. B} \textbf{414} (1994), 191--212. \href{https://arxiv.org/abs/hep-th/9306096}{arXiv:hep-th/9306096}.
\bibitem{LW} A. Libgober and J. Wood, Uniqueness of the complex structure on K\"ahler manifolds of certain homotopy types, \emph{J. Differential Geom.} \textbf{32} (1990), 139--154.
\bibitem{LM} I. Luengo and A. Melle, A formula for the Milnor number, \emph{C. R. Acad. Sci. Paris S\'er. I Math.} \textbf{321} (1995), 1473--1478.
\bibitem{Ma} Y. Ma, Newton spectra and counterexamples to the Hertling and Dimca variance conjectures, version~4 (5 December 2026), \href{https://doi.org/10.5281/zenodo.24862767}{doi:10.5281/zenodo.24862767}.
\bibitem{MSS} L. Maxim, M. Saito and J. Sch\"urmann, Spectral Hirzebruch--Milnor classes of singular hypersurfaces, \emph{Math. Ann.} \textbf{377} (2020), 281--315.
\bibitem{Mil} J. Milnor, \emph{Singular Points of Complex Hypersurfaces}, Annals of Mathematics Studies \textbf{61}, Princeton Univ. Press, 1968.
\bibitem{Sai} M. Saito, On Steenbrink's conjecture, \emph{Math. Ann.} \textbf{289} (1991), 703--716.
\bibitem{SaiDescent} M. Saito, Descent of nearby cycle formula for Newton non-degenerate functions, \href{https://arxiv.org/abs/2004.12367v3}{arXiv:2004.12367v3} (2023).
\bibitem{SWZ} Q. Shi, Y. Wang and H. Zuo, Spectrum, Tjurina spectrum, and Hertling conjecture for singularities of modality $\leq3$, \href{https://arxiv.org/abs/2602.17230}{arXiv:2602.17230} (2026).
\bibitem{Ste} J. H. M. Steenbrink, The spectrum of hypersurface singularities, \emph{Ast\'erisque} \textbf{179--180} (1989), 163--184.
\bibitem{Tim} K. Timmerscheidt, Mixed Hodge theory for unitary local systems, \emph{J. Reine Angew. Math.} \textbf{379} (1987), 152--171.
\bibitem{Var} A. N. Varchenko, The complex exponent of a singularity does not change along strata $\mu=\mathrm{const}$, \emph{Funct. Anal. Appl.} \textbf{16} (1982), 1--9.
\bibitem{Wit} E. Witten, On the Landau--Ginzburg description of $N=2$ minimal models, \emph{Internat. J. Modern Phys. A} \textbf{9} (1994), 4783--4800. \href{https://arxiv.org/abs/hep-th/9304026}{arXiv:hep-th/9304026}.
\end{thebibliography}
\end{document}